\documentclass{amsart}
\usepackage{amssymb,mathtools}
\usepackage[hidelinks]{hyperref}
\newtheorem{theorem}{Theorem}[section]
\newtheorem{maintheorem}{Theorem}

\newtheorem{maincorollary}[maintheorem]{Corollary}
\newtheorem{proposition}[theorem]{Proposition}
\newtheorem{lemma}[theorem]{Lemma}
\newtheorem{corollary}[theorem]{Corollary}
\theoremstyle{remark}
\newtheorem{remark}[theorem]{Remark}
\newcommand{\T}{{S^1}}\newcommand{\Q}{\mathbb Q}
\newcommand{\Z}{\mathbb Z}\newcommand{\F}{\mathbb F}
\newcommand{\im}{\operatorname{im}}\newcommand{\tr}{\operatorname{tr}}

\newcommand{\La}{\Lambda}
\newcommand{\id}{\mathrm{id}}\newcommand{\supp}{\operatorname{supp}}
\numberwithin{equation}{section}
\hypersetup{bookmarksdepth=2,pdftitle={A solution to the closed geodesic problem for simply connected manifolds},
 pdfauthor={Yi Wang}}
\title[The closed geodesic problem]{A solution to the closed geodesic problem\\for simply connected manifolds}
\author{Yi Wang}
\address{Hetao Institute of Mathematics and Interdisciplinary Sciences, Shenzhen, China}
\email{\href{mailto:wangyi@himis-sz.cn}{wangyi@himis-sz.cn}}
\begin{document}
\begin{abstract}
We show that every simply connected closed Riemannian manifold $M$ of dimension
at least two admits infinitely many geometrically distinct prime closed geodesics.
Our method combines Morse theory on the free loop space $\Lambda M$, length and
filling estimates based on string topology operations, and $S^1$-equivariant
localization under $p$-fold iteration. Assuming finitely many closed geodesic
images, these ingredients force the traces of the time reversal action on
$H^*(\Lambda M,M;\mathbb F_p)$ in certain adjacent degrees to agree for
sufficiently large primes $p$, contradicting a Sullivan model calculation over
$\mathbb Q$ followed by reduction modulo $p$.
\end{abstract}
\maketitle
\tableofcontents

\section{Introduction}\label{sec:introduction}
\subsection{Background}\label{subsec:background}
The classical closed geodesic problem asks whether every Riemannian metric
on a closed connected manifold $M$ of dimension $n\ge2$ admits infinitely
many geometrically distinct prime closed geodesics \cite[\S1]{OanceaSurvey}.
Here, two closed geodesics are \emph{geometrically distinct} if their images
differ, and a nonconstant closed geodesic is \emph{prime} if it is not an
iterate of a shorter closed geodesic.

If $\pi_1(M)$ is infinite, the answer is affirmative, for example, when
its conjugacy classes cannot all be represented by powers of finitely many
elements of the group \cite[\S1]{OanceaSurvey}, but the general case
remains open. If $\pi_1(M)$ is finite, the problem is reduced to the simply
connected case by passing to the universal cover.

For simply connected $M$, a major advance on this problem is due to Gromoll--Meyer
\cite[Theorem~4]{GM}, who gave an affirmative answer when the free loop space $\Lambda M$
of $M$ has unbounded rational Betti numbers; Vigu\'e-Poirrier--Sullivan \cite[p.~637]{VPS}
later showed that this hypothesis holds precisely when the cohomology ring
$H^*(M;\Q)$ requires at least two generators.
Grove--Tanaka \cite[Main Theorem]{GroveTanaka} extended the Gromoll--Meyer
criterion to unbounded Betti numbers of $\Lambda M$ over an arbitrary field.
The criterion does not apply to simply connected compact
rank-one symmetric spaces (CROSSes), including spheres \cite[Theorem~8]{Ziller}.
Bangert \cite{BangertTwo} and Franks \cite{FranksTwo}
settled the case $M=S^2$. Recently, OpenAI \cite{OpenAI}
proved the result for $M=S^n$ with $n\ge3$, and Chen--Deng--Zhang
\cite{CDZ} extended it to every simply connected CROSS.
These results left the general simply connected case open.

\begin{remark}\label{rem:doubling-scope}
Both \cite[Theorem~1.1]{OpenAI} and \cite[Theorem~1.1]{CDZ} are stated for the standard smooth structures.
With additional work in algebraic topology, their equivariant doubling argument extends to
simply connected closed $M$ with singly generated
$H^*(M;\F_2)$, e.g.,\ exotic spheres and other simply connected homotopy CROSSes.
We omit a proof of this claim, since Theorem~\ref{main} below gives a stronger result.
\end{remark}

For more background on the closed geodesic problem, including results for generic
metrics, see the survey by Oancea \cite{OanceaSurvey}.

\subsection{Main results}\label{subsec:main-results}
In this paper, we settle the closed geodesic problem for all Riemannian
metrics on simply connected closed manifolds.
\begin{maintheorem}\label{main}
Every simply connected closed Riemannian manifold of dimension $n\ge2$
has infinitely many geometrically distinct prime closed geodesics.
\end{maintheorem}
If $\pi:\widetilde{M}\to M$ is a finite cover with the pullback metric,
every nonconstant closed geodesic on $\widetilde{M}$ projects to an iterate
of a prime closed geodesic on $M$, and each closed geodesic image on $M$ has at most
$\deg\pi$ distinct images above it.
Hence, Theorem~\ref{main} implies the following.
\begin{maincorollary}\label{cover}
Every closed Riemannian manifold of dimension $n\ge2$ with finite
fundamental group has infinitely many geometrically distinct prime closed geodesics.
\end{maincorollary}

\subsection{Idea of the proof}\label{subsec:proof-strategy}
Suppose, to the contrary, that a simply connected closed manifold $M$ of dimension $n\geq 2$ admits
a Riemannian metric with only finitely many closed geodesic images. The
Morse inequalities, together with index and local homology estimates for
iterates of prime closed geodesics, give a uniform bound on
$\dim H^j(\Lambda M;\Q)$ \cite[Theorem~4]{GM}. By \cite[p.~637]{VPS},
this is possible only when $H^*(M;\Q)$ is singly generated.

For such $M$, we supplement the classical iteration estimates with
critical-length and uniform filling estimates for the relative homology
of $(\Lambda M,M)$, using operations in string topology \cite{ChasSullivan}
and techniques adapted from \cite[\S5]{OpenAI} and \cite[\S2]{CDZ}.
The estimates (Theorem~\ref{th:ordinary}) hold without the finite geodesic assumption and may be of independent interest.
Together with $S^1$-equivariant localization to the loops fixed by
the subgroup $C_p\subset S^1$ of order $p$, which are precisely the $p$-fold iterates, these estimates allow us to compare the
traces of time reversal $\rho\colon\gamma(t)\mapsto\gamma(-t)$ acting on
$H^j(\Lambda M,M;\F_p)$ in certain adjacent degrees for sufficiently large primes~$p$.

As we cross a positive critical length, the change in the trace of $\rho^*$
involves local cohomology and connecting maps. The local traces vanish
because the two orientations of each closed geodesic give distinct
$S^1$-orbits exchanged by $\rho$. Let $J$ be any strictly increasing arithmetic sequence of positive integers of parity opposite to $n$.
Under the finite geodesic assumption, for every sufficiently large prime number $p$
there are arbitrarily large degrees $j\in J$ for which the $\F_p$-traces on the
relevant connecting map images vanish at every contributing critical length.
For those $j$, the global traces of $\rho^*$ in degrees $j$ and $j-1$ agree.
However, if $n\ge4$, a calculation using Sullivan models gives such a sequence $J$ for which
these two traces differ over $\Q$ for every sufficiently large $j\in J$;
this difference persists over $\F_p$ for sufficiently large primes $p$, yielding a contradiction.
For $n=2,3$, there is no such contradiction, but $M$ is diffeomorphic to a sphere, so the results \cite{BangertTwo,FranksTwo,OpenAI} apply.

\begin{remark}\label{rem:reversal}
Katok \cite{Katok} constructed irreversible Finsler metrics on spheres with only finitely
many prime closed geodesics. In these examples the energy is
not invariant under time reversal, suggesting that this symmetry plays an
essential role in the Riemannian case. This distinction was already known to experts
(cf.~\cite[Remark~6.4]{OanceaSurvey}). The equivariant doubling arguments
in \cite[\S1.1]{OpenAI} and \cite[\S\S1.5--1.6]{CDZ} also use loop reversal.
\end{remark}

\subsection{Organization of the paper}\label{subsec:organization}
Section~\ref{sec:based-coproduct} uses algebraic models to compute the Pontryagin product and the based loop coproduct.
Section~\ref{sec:ordinary} uses a cutting homotopy to prove the critical-length and uniform filling estimates for relative free loop homology.
Section~\ref{sec:equiv} uses equivariant localization to control the trace of loop reversal on the images of connecting maps at critical lengths.
Section~\ref{sec:trace} uses Sullivan models to compute the reversal traces on $H^j(\Lambda M,M;\Q)$, reduces them modulo sufficiently large primes, and completes the proof.

\subsection{Notation and conventions}\label{subsec:notation}
We mainly follow \cite{OanceaSurvey}.
Throughout the paper, $(M,g)$ is a closed Riemannian manifold of dimension $n$.
Write $S^1=\mathbb R/\Z$, $C_m=(\frac1m\Z)/\Z\subset S^1$ for $m\ge1$, and $\F_p=\Z/p\Z$ for a prime $p$.
Denote by $\Lambda M=H^1(S^1,M)$ the Hilbert manifold of free
loops in $M$ of Sobolev class $H^1=W^{1,2}$.
We identify each $x\in M$ with the constant loop at $x$. Write $\operatorname{ev}_0:\Lambda M\to M$, $\gamma\mapsto\gamma(0)$, for evaluating a loop at zero.
The group $O(2)$ acts on $\Lambda M$: the circle $S^1\cong SO(2)$ rotates loops by $(s\cdot\gamma)(t)=\gamma(t+s)$, and time reversal induces an involution $\rho$ on $\Lambda M$, called \emph{loop reversal}, given by $(\rho\gamma)(t)=\gamma(-t)$.
The inclusion $\Lambda M\hookrightarrow C^0(S^1,M)$ into the space of continuous
free loops is a homotopy equivalence.
Define the length, energy, and norm functionals on $\Lambda M$ by
\[
 L(\gamma)=\int_0^1|\dot\gamma(t)|_g\,dt,\qquad
 E(\gamma)=\int_0^1|\dot\gamma(t)|_g^2\,dt,\qquad F(\gamma)=\sqrt{E(\gamma)} .
\]
Then $L,E,F$ are $O(2)$-invariant, and $L(\gamma)\le F(\gamma)$ with equality exactly for loops at constant speed.
The critical points of $E$ and $F$ at positive values are precisely the nonconstant closed geodesics.
For $a>0$ denote the open energy sublevel set by $\Lambda_a=\{F<a\}=\{E<a^2\}\subset\Lambda M$ and set $\Lambda_\infty=\Lambda M$.
For $m\ge1$, the $m$th iterate of $\gamma$ is given by
$(I_m\gamma)(t)=\gamma_m(t)=\gamma(mt)$.
Iteration satisfies $L(I_m\gamma)=mL(\gamma)$ and $F(I_m\gamma)=mF(\gamma)$.

\subsection*{A brief chronology}
\begingroup
\addtolength{\leftmargini}{-0.5em}
\begin{enumerate}
\item On November 25, 2026, the author obtained a proof of Theorem~\ref{main} and Corollary~\ref{cover}. He has since been polishing the manuscript.
\item On November 28, Chen--Deng--Zhang submitted the second version of their preprint \cite{CDZ} to arXiv. They proved the result for CROSSes and stated in Section~7 that the general simply connected case remained open.
\item On December 10, the Yau Mathematical Sciences Center at Tsinghua University \href{https://ymsc.tsinghua.edu.cn/info/1053/2578.htm}{announced} on its website that the author would give an invited talk on the results of this paper, scheduled for December~17. The abstract mentioned ``the essential role of the time reversal action on loop space cohomology.''
\item On December 12, Chen--Deng--Zhang submitted to arXiv a new preprint \cite{CDZgeneral} proving the results of Theorem~\ref{main} and Corollary~\ref{cover}.
\end{enumerate}
\endgroup

\subsection*{Acknowledgement}
The author would like to thank the organizers and speakers of the online seminar
``Working Group on Closed Geodesics'', for helping him understand OpenAI's solution
\cite{OpenAI} of the closed geodesic problem for spheres.

\subsection*{Statement on AI use}
This work is substantially AI-assisted.
While studying the preprints \cite{OpenAI,CDZ}, the author observed the fact mentioned in Remark~\ref{rem:doubling-scope}.
This led him to think about whether cutting
loops and studying the $p$-fold iteration map equivariantly, with $p$
ranging over the primes, could treat the case with singly generated $H^*(M;\Q)$. A proof along these lines emerged from discussions with
ChatGPT~6 Astra and 6.2 Astra. The author has reorganized the proof, and takes full responsibility for the results.

\section{Based loop product and coproduct}\label{sec:based-coproduct}
\subsection{Setup}
Assume $M$ is simply connected, $n\ge2$, and $H^*(M;\Q)$ is singly generated.
For $0\leq j\leq n$, put $H^j_{\mathrm{free}}(M;\Z)=H^j(M;\Z)/\operatorname{Tor}H^j(M;\Z)$
and write the image of $a\in H^j(M;\Z)$ in this quotient as $\bar a$.
Let $d$ be the least positive integer with $H^d(M;\Q)\ne0$, then $d\geq2$ and $\dim_{\Q}H^d(M;\Q)=\operatorname{rank}_{\Z}H^d(M;\Z)=1$.
Choose $x_\Z\in H^d(M;\Z)$ such that $\overline{x_\Z}$ spans $H^d_{\mathrm{free}}(M;\Z)$.
Let $R$ be a commutative ring with a homomorphism $\varphi_R\colon\Z\to R$,
and define $x_R\in H^d(M;R)$ by the induced map
\[
 H^d(M;\Z)\to H^d(M;R),\qquad x_\Z\mapsto x_R.
\]
We mostly use $R=\Q$, $\mathbb R$, or a localization of $\Z$ with $\varphi_R$ the natural inclusion,
and $R=\F_p=\Z/p\Z$ with $\varphi_R$ the natural quotient.
Set $A_R=R[x]/(x^{h+1})$, where $h\ge1$ satisfies $n=hd$ and $x$ is a formal variable of degree $d$.
Then
\[
 H^*(M;\Q)=\Q[x_\Q]/(x_\Q^{h+1})\cong A_\Q.
\]
Note that if $d$ is odd, then $h=1$.

\subsection{Based loop homology and the Pontryagin product}\label{sec:based}
Fix a basepoint $o\in M$ and write $\Omega M=\operatorname{ev}_0^{-1}(o)\subset\Lambda M$.
Fix an orientation of $M$, and denote by $[M]\in H_n(M;\Z)$ the fundamental class. Define a set
\begin{equation}\label{eq:exceptional-primes}
 S=\bigl\{p\text{ prime}: p\mid (h+1)\cdot\#\operatorname{Tor}H^*(M;\Z)\cdot\langle x_\Z^h,[M]\rangle\bigr\},
\end{equation}
namely, $S$ consists of the torsion primes of $H^*(M;\Z)$ and the prime
divisors of $(h+1)\langle x_\Z^h,[M]\rangle$.
The integer $\langle x_\Z^h,[M]\rangle$ is independent of the choice of $x_\Z$ and orientation up to sign. Thus $S$ depends only on $M$.

\begin{lemma}\label{lem:cochain-model}
For $R=\Z[S^{-1}]$, $\Q$, $\mathbb R$, or $\F_p$ with $p\notin S$, the following hold.
\begin{enumerate}
\item[\textup{(i)}] $H^*(M;R)\cong A_R$ as graded $R$-algebras.
\item[\textup{(ii)}] $C^*(M;R)\simeq A_R$ as augmented associative dg $R$-algebras.
Here, $\simeq$ means being weakly equivalent, i.e., connected by a zig-zag of quasi-isomorphisms.
\end{enumerate}
\end{lemma}
\begin{proof}
For each $R$ as given, since all torsion primes of $H^*(M;\Z)$ lie in $S$,
the Universal Coefficient Theorem gives
\begin{equation}\label{eq:coefficient-isomorphism}
 H^j(M;\Z)\otimes_{\Z}R \cong H^j(M;R).
\end{equation}
Thus $H^j(M;R)$ is free of rank one for $j=0,d,\ldots,hd$ and vanishes elsewhere.
For $1\le i\le h$, choose $u_i\in H^{id}(M;\Z)$ such that $\overline{u_i}$ spans $H^{id}_{\mathrm{free}}(M;\Z)$,
then $\overline{x_\Z}^i=m_i\overline{u_i}$ for some nonzero integer $m_i$.
Since $H^n(M;\Z)=\Z$ is torsion-free, we have $(x_\Z^i-m_i u_i)\cup x_\Z^{h-i}=0$, and hence
$\langle x_\Z^h,[M]\rangle=m_i\langle u_i\cup x_\Z^{h-i},[M]\rangle$.
Thus $m_i$ is invertible in $R$.
Under the isomorphism~\eqref{eq:coefficient-isomorphism}, $m_i u_i\otimes 1$ maps to $x_R^i$, so $x_R^i$ spans $H^{id}(M;R)$.
Hence $x\mapsto x_R$ induces an isomorphism $A_R\cong H^*(M;R)$ of graded $R$-algebras, which proves (i).
We prove (ii) after Lemma~\ref{lem:based-bar-comparison}.
\end{proof}

\begin{remark}\label{rem:wu-manifold}
By Lemma~\ref{lem:cochain-model}(i), $H^*(M;\F_p)$ is singly generated for all $p\notin S$,
in particular for all sufficiently large primes $p$. On the other hand, $H^*(M;\F_2)$ need not be singly generated.
For example, the Wu manifold $W=SU(3)/SO(3)$ is a simply connected rational homology $5$-sphere
with $H^2(W;\F_2)\cong H^3(W;\F_2)\cong\Z/2$.
\end{remark}

\begin{lemma}\label{lem:based-bar-comparison}
Let $R$ be as in Lemma~\ref{lem:cochain-model}. For the reduced bar
construction $BA_R$ and its graded $R$-linear dual $(BA_R)^\vee$, there is an
isomorphism of graded $R$-algebras
\[
 H_*(\Omega M;R)\cong H_*((BA_R)^\vee)
\]
identifying the Pontryagin product with the product dual to deconcatenation.
\end{lemma}
\begin{proof}
Let $C$ be the (coaugmented coassociative) dg coalgebra of $1$-reduced normalized singular chains on $(M,o)$ over $R$.
The natural inclusion $C\hookrightarrow C_*(M;R)$ into normalized singular chains
is a quasi-isomorphism of dg coalgebras since $M$ is simply connected.
Adams' cobar theorem \cite{AdamsCobar}
gives $H_*(\Omega M;R)\cong H_*(\operatorname{Cobar}(C))$ as algebras.
Thus it suffices to show that $H_*(\operatorname{Cobar}(C))\cong H_*((BA_R)^\vee)$ as algebras.

Observe that $(BA_R)^\vee\cong\operatorname{Cobar}(A_R^\vee)$ as dg algebras.
Indeed, since $A_R$ is simply connected, i.e., $A_R^0=R$ and $A_R^1=0$, a reduced bar word $[a_1|\cdots|a_s]$ of length $s$
with $a_i\in(x)$ has degree $\sum_{i=1}^s(|a_i|-1)\ge s$, so the direct product over word lengths in $(BA_R)^\vee$ equals
the direct sum degreewise (cf.~\cite[\S3.3]{RiveraWang}).
Then since $A_R$ is finite free over $R$, we get a linear isomorphism
$(BA_R)^\vee\cong\operatorname{Cobar}(A_R^\vee)$.
The dg algebra structures are identified since the product on $A_R$ dualizes to the coproduct on $A_R^\vee$.

To compare $\operatorname{Cobar}(C)$ with $\operatorname{Cobar}(A_R^\vee)$, we construct quasi-isomorphisms of simply connected dg coalgebras
$C\leftarrow D\to A_R^\vee$.
Write $B_j=\partial C_{j+1}$. Since $R$ is a PID,
$B_{n-1}\subset C_{n-1}$ is free, so the exact sequence
$0\to H_n(C)\to C_n/B_n\to B_{n-1}\to0$ splits.
Thus $C_n/B_n\cong R\oplus B_{n-1}$ is free, and $C_n=B_n\oplus L$ for some $L$.
Let $D\subset C$ be the dg subcoalgebra with $D_j=C_j$ $(j<n)$, $D_n=L$,
and $D_j=0$ $(j>n)$. Then the inclusion $D\hookrightarrow C$ is a quasi-isomorphism.

Choose a normalized singular $d$-cocycle $c$ on $M$ representing $x_R$. Define
\[
 \Phi:D\to A_R^\vee,\qquad \Phi(z)(x^i)=\langle c^i,z\rangle
 \quad(0\le i\le h).
\]
Since $\deg c^{h+1}>n$ and hence $c^{h+1}|_D=0$,
the dual map $\Phi^\vee\colon A_R\to D^\vee$, $x^i\mapsto c^i|_D$,
is a dg algebra map, so $\Phi$ is a dg coalgebra map.
By Lemma~\ref{lem:cochain-model}(i) and the Universal Coefficient Theorem, $\Phi$ is a quasi-isomorphism.
Since $\operatorname{Cobar}$ preserves quasi-isomorphisms between simply connected dg coalgebras
\cite[Remark~3.1]{MedinaRivera}, the quasi-isomorphisms $C\leftarrow D\to A_R^\vee$ imply
$H_*(\operatorname{Cobar}(C))\cong H_*(\operatorname{Cobar}(A_R^\vee))$.
\end{proof}

\begin{proof}[Proof of Lemma~\ref{lem:cochain-model}(ii)]
Consider the dg coalgebra quasi-isomorphisms constructed above, $C_*(M;R)\leftarrow C\leftarrow D\to A_R^\vee$.
Since the torsion primes of $H_*(M;\Z)$ are invertible in $R$, naturality of the Universal Coefficient Theorem implies
$C^*(M;R)\simeq A_R^{\vee\vee}\cong A_R$ as augmented associative dg $R$-algebras.
\end{proof}

\begin{lemma}\label{lem:dual-bar-algebra}
Let $R$ be a commutative ring and let $A_R=R[x]/(x^{h+1})$, where $h\ge2$
and $x$ has even degree $d\ge2$. Then there is a graded $R$-algebra isomorphism
\[
 H_*((BA_R)^\vee)\cong E_R(\alpha)\otimes_R R[y]
\]
with $\deg\alpha=d-1$ and $\deg y=(h+1)d-2$, where $R[y]$ is the polynomial algebra on $y$
and $E_R(\alpha)=R[\alpha]/(\alpha^2)$ is the exterior algebra on $\alpha$.
\end{lemma}
\begin{proof}
Let $\varepsilon\colon A_R\to R$ be the augmentation with $\ker\varepsilon=(x)$.
Viewing $R$ as a left $A_R$-module, the normalized bar resolution $P_\bullet\to R$ \cite[Exercise~8.6.4]{Weibel} has
$P_s=A_R\otimes_R (x)^{\otimes_R s}$ at resolution level $s$. For $a_i\in(x)$,
\[
 \partial_P(1\otimes[a_1|\cdots|a_s])
 =a_1\otimes[a_2|\cdots|a_s]+1\otimes\partial_B[a_1|\cdots|a_s],
\]
where $\partial_B$ is the reduced bar differential. When we apply $R\otimes_{A_R}-$,
the first term vanishes since $\varepsilon(a_1)=0$. Thus $R\otimes_{A_R}P_\bullet\cong BA_R$,
and
\[
 \operatorname{Hom}_{A_R}(P_\bullet,R)
 \cong\operatorname{Hom}_R(R\otimes_{A_R}P_\bullet,R)\cong(BA_R)^\vee .
\]
To compute the homology groups, take the periodic free resolution $Q_\bullet\to R$,
\[
 \cdots\xrightarrow{x^h} A_R\xrightarrow{x} A_R\xrightarrow{x^h} A_R\xrightarrow{x} A_R
 \xrightarrow{\varepsilon}R\to0.
\]
Since every two free resolutions of the same module are chain homotopy equivalent,
\[
 (BA_R)^\vee\cong\operatorname{Hom}_{A_R}(P_\bullet,R)
 \simeq\operatorname{Hom}_{A_R}(Q_\bullet,R).
\]
The complex $\operatorname{Hom}_{A_R}(Q_\bullet,R)$ has zero differential since $x$ and $x^h$ act by zero on $\operatorname{Hom}_{A_R}(A_R,R)=R$.
For $s\ge0$, denote by $e_s$ the generator of $Q_s$ corresponding to $1\in A_R$.
Then $\partial_Q e_{2m+1}=x e_{2m}$ and $\partial_Q e_{2m+2}=x^h e_{2m+1}$, so $\deg e_{2m}=m(h+1)d$ and $\deg e_{2m+1}=m(h+1)d+d$.
In $H_*((BA_R)^\vee)$, $e_s$ contributes a copy of $R$ at degree $\deg e_s-s$, so
$H_i((BA_R)^\vee)=R$ for $i=m((h+1)d-2),\,m((h+1)d-2)+d-1$ ($m\ge0$), and is zero elsewhere.

Since $d\ge2$, the first two copies of $R$ in positive degrees of $H_*((BA_R)^\vee)$ occur
in degrees $d-1$ and $(h+1)d-2$, at resolution levels $1$ and $2$, respectively.
The bar words in these bidegrees are $[x]$ at level $1$ and
$[x^i|x^k]$ with $i+k=h+1$ at level $2$. Accordingly, take
$f_1,f_2\in(BA_R)^\vee$ given by
\[
 f_1([x^i])=\mathbf1_{i=1},\qquad
 f_2([x^i|x^k])=\mathbf1_{i+k=h+1},
\]
each vanishing on words of other lengths. Then
$\partial_B^\vee f_1=\partial_B^\vee f_2=0$. Indeed, $\partial_B^\vee f_1=0$
because $f_1$ vanishes on $(x)^2$, and since $d$ is even,
\[
\begin{aligned}
 (\partial_B^\vee f_2)([x^i|x^j|x^k])
 &=f_2([x^{i+j}|x^k])+(-1)^{id-1}f_2([x^i|x^{j+k}])\\
 &=\mathbf1_{i+j+k=h+1}-\mathbf1_{i+j+k=h+1}=0.
\end{aligned}
\]
Write $\alpha=[f_1]$ and $y=[f_2]$.
To detect their products, let $w_m=[x^h|x|\cdots|x^h|x]$ consist of $m$
copies of $[x^h|x]$, with $w_0=[]$. Then $\partial_B w_m=\partial_B[x|w_m]=0$
since $x^{h+1}=0$. Observe that
$f_2^m(w_m)=(f_1f_2^m)([x|w_m])=1$,
so $y^m$ and $\alpha y^m$ span the copy of $R$ in $H_*((BA_R)^\vee)$
at degrees $m((h+1)d-2)$ and $m((h+1)d-2)+d-1$, respectively. We have
$(f_1f_2)([x|x^h|x])=(f_2f_1)([x|x^h|x])=1$, so $\alpha y=y\alpha$.
Since $h\ge2$, we have $\alpha^2\in H_{2(d-1)}((BA_R)^\vee)=0$.
There are no further relations, since $y^m$ and $\alpha y^m$ ($m\ge0$) form an $R$-basis for $H_*((BA_R)^\vee)$ in distinct degrees.
\end{proof}

\begin{corollary}\label{cor:based-algebra}
For $R$ as in Lemma~\ref{lem:cochain-model} and $h\ge2$, the Pontryagin algebra is
\begin{equation}
 H_*(\Omega M;R)\cong E_R(\alpha)\otimes_R R[y],
 \label{eq:basedalgebra}
\end{equation}
where $\alpha$ and $y$ correspond under Lemma~\ref{lem:based-bar-comparison}
to the classes in Lemma~\ref{lem:dual-bar-algebra}.
\end{corollary}

\begin{lemma}\label{lem:based-cap}
Suppose $h\ge2$ and let $\alpha^*\in H^{d-1}(\Omega M;R)$ be dual to $\alpha$. Then for every $j\ge0$,
$\alpha^*\cap(\alpha y^j)=y^j$, where $\cap$ is the cap product.
\end{lemma}
\begin{proof}
Denote by $\Delta$ the Alexander--Whitney coproduct and by $\cdot$ the Pontryagin product on $H_*(\Omega M;R)$.
Then $(H_*(\Omega M;R),\cdot,\Delta)$ is a graded Hopf algebra over $R$. In particular, $\Delta$ is an algebra homomorphism. By Corollary~\ref{cor:based-algebra},
$H_i(\Omega M;R)=0$ for $0<i<\deg y$ with $i\ne d-1$. Then by degree reasons,
$\Delta(\alpha)=\alpha\otimes1+1\otimes\alpha$ and $\Delta(y)=y\otimes1+1\otimes y$.
It follows that $\Delta(\alpha y^j)=(\alpha\otimes1+1\otimes\alpha)(y\otimes1+1\otimes y)^j$.
Its component in $H_{d-1}\otimes H_*$ is $\alpha\otimes y^j$, so
$\alpha^*\cap(\alpha y^j)=(\langle\alpha^*,-\rangle\otimes\id)\Delta(\alpha y^j)=\langle\alpha^*,\alpha\rangle y^j=y^j$.
\end{proof}

\subsection{The based loop coproduct}\label{sec:coproduct}
The loop coproduct on $\Omega M$ (also defined for $\Lambda M$), due to Sullivan \cite{Sullivan} and Goresky--Hingston \cite{GH}, is an operation
\[
 \vee_{\mathrm{GH}}:H_j(\Omega M,\{o\};R)\to H_{j+1-n}\bigl(\Omega M\times\Omega M,(\{o\}\times\Omega M)\cup(\Omega M\times\{o\});R\bigr),
\]
defined by cutting loops $\gamma$ at times $t\in[0,1]$ when $\gamma(t)=\gamma(0)=o$.
Clivio \cite{Clivio} lifted $\vee_{\mathrm{GH}}$ to an operation
$\vee:H_j(\Omega M;R)\to H_{j+1-n}(\Omega M\times\Omega M;R)$ defined on ordinary homology.
Whenever $H_*(\Omega M;R)$ is free over $R$, which is true for our choices $R=\Z[S^{-1}]$, $\Q$, $\mathbb R$, and $\F_p$ ($p\notin S$) by \eqref{eq:basedalgebra} and \eqref{eq:sphere} below, the cross product
$H_*(\Omega M;R)\otimes_R H_*(\Omega M;R)\to H_*(\Omega M\times\Omega M;R)$ is an isomorphism.
Thus, we may freely identify these two groups, so that $\vee$ now reads as a coproduct
\[
 \vee:H_j(\Omega M;R)\to
 \bigoplus_{k+l=j+1-n} H_k(\Omega M;R)\otimes_R H_l(\Omega M;R).
\]
Then the Sullivan relation \cite[Proposition~3.13]{Clivio} takes the form
\begin{equation}
 \vee(ab)=\vee(a)(1\otimes b)
       +(-1)^{(1-n)\deg a}(a\otimes1)\vee(b).
 \label{eq:sullivan}
\end{equation}
Therefore, to compute $\vee$, it suffices to look at generators of the Pontryagin algebra.

Suppose first that $h\ge2$. Over $R=\Z[S^{-1}]$, $\Q$, $\mathbb R$, or $\F_p$ ($p\notin S$), Corollary~\ref{cor:based-algebra} gives an $R$-basis $y^m,\alpha y^m$ $(m\ge0)$ of $H_*(\Omega M;R)$.
We choose $\alpha,y$ over $\Z[S^{-1}]$ and use their images over the other rings.
Since $\deg\alpha<n-1$ and $\deg y=n+d-2$, we have $\vee(\alpha)=0$ and
$\vee(y)=a_R(\alpha\otimes1)+b_R(1\otimes\alpha)$ for unique $a_R,b_R\in R$.
As $\deg\alpha$ is odd, $n$ and $\deg y$ are even, and $\alpha^2=0$, \eqref{eq:sullivan} gives
\mbox{$-b_R\,\alpha\otimes\alpha=\vee(\alpha y)=\vee(y\alpha)=a_R\,\alpha\otimes\alpha$}.
Put $\kappa_R=a_R=-b_R$. Then $\vee(y)=\kappa_R(\alpha\otimes1-1\otimes\alpha)$ and
$\vee(\alpha y)=\kappa_R\alpha\otimes\alpha$. The coefficient $\kappa_R$ is compatible with the natural maps
$\Z[S^{-1}]\hookrightarrow\Q\hookrightarrow\mathbb R$ and
$\Z[S^{-1}]\to S^{-1}\F_p=\F_p$ ($p\notin S$), and for simplicity, we may just denote it by $\kappa$.

Iteration of \eqref{eq:sullivan} gives that for each $k\ge1$,
\begin{align}
 \vee(y^k)&=\kappa\sum_{i+j=k-1}
       (\alpha y^i\otimes y^j-y^i\otimes\alpha y^j),\notag\\
 \vee(\alpha y^k)&=\kappa\sum_{i+j=k-1}
       \alpha y^i\otimes\alpha y^j.\label{eq:coproduct}
\end{align}

\begin{lemma}\label{lem:one}
$\kappa_R\ne0$ for $R=\mathbb R$, $\Z[S^{-1}]$, $\Q$, or $\F_p$ with $p\gg0$ prime.
\end{lemma}
\begin{proof}
We first work over $\mathbb R$. Let $i_*\colon H_*(\Omega M;\mathbb R)\to H_*(\Omega M,\{o\};\mathbb R)$ be the natural map.
Since $\vee_{\mathrm{GH}} i_*=(i_*\otimes i_*)\vee$ by \cite[Proposition~2.12]{Clivio},
we have $\vee_{\mathrm{GH}}i_*(\alpha y)=\kappa\,i_*(\alpha)\otimes i_*(\alpha)$.
Denote by $\wedge_{\mathrm{GH}}$ the Goresky--Hingston product on $H^*(\Omega M,\{o\};\mathbb R)$ dual to $\vee_{\mathrm{GH}}$. Then
for $v\in H^{d-1}(\Omega M,\{o\};\mathbb R)$,
\[
 \langle v\mathbin{\wedge_{\mathrm{GH}}}v,i_*(\alpha y)\rangle
 =\langle v\times v,\vee_{\mathrm{GH}}i_*(\alpha y)\rangle .
\]
Since $i_*(\alpha y)$ spans $H_{n+2d-3}(\Omega M,\{o\};\mathbb R)$ by Corollary~\ref{cor:based-algebra},
it suffices to find $v$ with $v\mathbin{\wedge_{\mathrm{GH}}}v\ne0$.

We use known computations for the free loop space and the fact that
$\wedge_{\mathrm{GH}}$ is compatible with the inclusion $\iota:(\Omega M,\{o\})\hookrightarrow(\Lambda M,M)$
\cite[(9.4.1)]{GH}.
Choose a closed form $\omega\in\Omega^d(M)$ representing $x_{\mathbb R}$, then $x\mapsto\omega$ gives a quasi-isomorphism $A_{\mathbb R}\to\Omega^*(M)$.
Thus $A_{\mathbb R}$ with the Poincar\'e pairing is a commutative dg Frobenius algebra model for $M$, so that the results in \cite{NRW,NW} apply.
Specifically, with $\int_M\omega^h=\langle x_\Z^h,[M]\rangle\ne0$, the bases $\{x^j\}_{j=0}^h$ and $\{\langle x_\Z^h,[M]\rangle^{-1}x^{h-j}\}_{j=0}^h$ of $A_{\mathbb R}$ are dual under the Poincar\'e pairing, so the diagonal class is
\[
 \Delta_{A_{\mathbb R}}(1)=\langle x_\Z^h,[M]\rangle^{-1}\sum_{j=0}^h x^{h-j}\otimes x^j.
\]
Since $\Omega M=\operatorname{ev}_0^{-1}(o)$, applying the Eilenberg--Moore theorem to the Hochschild model of $\operatorname{ev}_0$ \cite[Theorem~4.13 and Example~4.15]{NRW} gives the reduced bar model $BA_{\mathbb R}$ for $\Omega M$, with $\iota^*$ modeled by
$a_0[a_1|\cdots|a_s]\mapsto\varepsilon(a_0)[a_1|\cdots|a_s]$.
Let $u\in H^{d-1}(\Lambda M,M;\mathbb R)$ be the class of the relative Hochschild cycle $1[x]$ and take $v=\iota^*u=[x]$.
Thus, \cite[Theorem~B]{NRW} gives
\[
 \begin{aligned}
 v\mathbin{\wedge_{\mathrm{GH}}}v
 &=\iota^*(u\mathbin{\wedge_{\mathrm{GH}}}u)
 =\pm \langle x_\Z^h,[M]\rangle^{-1}\sum_{j=0}^h\varepsilon(x^j)[x|x^{h-j}|x]\\
 &=\pm \langle x_\Z^h,[M]\rangle^{-1}[x|x^h|x] .
 \end{aligned}
\]
Here $[x|1|x]=0$ in the reduced bar construction and $\varepsilon(x^j)=0$ for $j>0$.
Since $(f_1f_2)([x|x^h|x])=1$ by Lemma~\ref{lem:dual-bar-algebra}, $[x|x^h|x]$ represents a nonzero class in $H^{n+2d-3}(BA_{\mathbb R})$, so $v\mathbin{\wedge_{\mathrm{GH}}}v\ne0$.
Thus $\kappa_{\mathbb R}\ne0$.

By compatibility with change of coefficients, $\kappa_{\Z[S^{-1}]}\ne0$ and $\kappa_\Q\ne0$.
Write $\kappa_{\Z[S^{-1}]}=a/b$ with $a,b\in\Z$ and all prime divisors of $b$ in $S$.
Since $a\ne0$, we have $\kappa_{\F_p}\ne0$ for every $p\notin S$ with $p\nmid a$, in particular for all sufficiently large primes~$p$.
\end{proof}

\begin{remark}\label{rem:kappa}
One can use the pairing between Chen's iterated integrals and Adams' cobar construction \cite[(4.6.3)--(4.6.4)]{Chen} to compute the value of $\kappa$.
In this paper, only the nonvanishing of $\kappa$ matters (see the proofs of Lemmas~\ref{lem:based-critical} and~\ref{lem:based-filling}).
\end{remark}

Now suppose $h=1$ and let $R$ be as in Lemma~\ref{lem:cochain-model}.

\begin{lemma}\label{lem:sphere-coproduct}
There is a class $\beta\in H_{n-1}(\Omega M;R)$ such that
\begin{equation}
 H_*(\Omega M;R)\cong R[\beta],\qquad
 \vee(\beta^k)=\sum_{i+j=k-1}(-1)^{i(n-1)}\beta^i\otimes\beta^j
 \quad(k\ge1).
 \label{eq:sphere}
\end{equation}
\end{lemma}
\begin{proof}
Let $f:M\to S^n$ be a smooth pointed map of degree $1$ obtained by collapsing the complement of an oriented
coordinate ball about $o$. Since $h=1$, $A_R\cong H^*(S^n;R)$, so $f_*\colon H_*(M;R)\to H_*(S^n;R)$ is an isomorphism
by Lemma~\ref{lem:cochain-model}(i) and the Universal Coefficient Theorem. Both $M$ and $S^n$ are simply connected, so
naturality of Adams' cobar isomorphism \cite{AdamsCobar} on homology and
\cite[Remark~3.1]{MedinaRivera} imply that
$(\Omega f)_*\colon H_*(\Omega M;R)\to H_*(\Omega S^n;R)$
is an isomorphism of algebras. By \cite[Example~3.14]{Clivio}, $H_*(\Omega S^n;\Z)\cong\Z[u]$ with $\vee(u)=1\otimes1$.
This also holds over $R$, and we put $\beta=(\Omega f)_*^{-1}(u)$.
Since $S^n$ is simply connected and $\deg f=1$, \cite[Corollary~4.5]{Clivio} gives $\vee(\beta)=1\otimes1$.
Finally, iterating \eqref{eq:sullivan} completes the proof.
\end{proof}

\section{Critical lengths and fillings in loop homology}\label{sec:ordinary}
\subsection{Statement of the estimates}
Let $\F$ be a field and let $(X,A)=(\Omega M,\varnothing)$,
$(\Lambda M,\varnothing)$, or $(\Lambda M,M)$. For $f=L$ or $F$ and $a>0$, put
$X_a^f=\{\gamma\in X:f(\gamma)<a\}$. In particular, $\Lambda M_a^F=\Lambda_a$.
Put $f(c)=\sup_{\gamma\in\supp c}f(\gamma)$ for $c\in C_*(X;\F)$, with the convention $\sup_{\varnothing} f=-\infty$.
For $0\ne z\in H_j(X,A;\F)$, define its \emph{critical level} by
\begin{align*}
 c(z,f)&=\inf\{a>0:z\in\im(H_j(X_a^f,A;\F)\to H_j(X,A;\F))\}\\
       &=\inf_{[u]=z}f(u),
\end{align*}
where $u\in C_j(X;\F)$ ranges over relative cycles representing $z$
\cite[\S4.1]{GH}.
For sufficiently small $a>0$, $\Omega M_a^f$ is contractible, so $c(z,f)>0$ for every $0\ne z\in H_j(\Omega M;\F)$ with $j>0$.
Denote by
\[
 i^\F_{a,j}:H_j(\Lambda_a,M;\F)\to H_j(\Lambda M,M;\F),\quad j\geq0,
\]
the maps induced by natural inclusion $\Lambda_a\subset\Lambda M$.

\begin{theorem}\label{th:ordinary}
Suppose $M$ is simply connected, $n\ge2$, and $H^*(M;\Q)$ is singly generated.
For $\F=\Q$ or $\F=\F_p$ with $p$ sufficiently large, there exist constants
$\vartheta_{\F},C_{\F},D_{\F}>0$ such that for every $j\ge0$ and $a>0$,
\begin{subequations}
\begin{gather}
 |c(z,F)-\vartheta_{\F}j|\le C_{\F}\qquad(0\ne z\in H_j(\Lambda M,M;\F)),\label{eq:relative-critical-length}\\
 \ker i^{\F}_{a,j}=\ker\big(H_j(\Lambda_a,M;\F)\to H_j(\Lambda_{a+D_{\F}},M;\F)\big).\label{eq:relative-uniform-filling}
\end{gather}
\end{subequations}
\end{theorem}
Equivalently, the first estimate \eqref{eq:relative-critical-length} says that $i^\F_{a,j}=0$ for
$a<\vartheta_\F j-C_\F$ and $i^\F_{a,j}$ is onto for $a>\vartheta_\F j+C_\F$.
The second estimate \eqref{eq:relative-uniform-filling} says that a relative cycle in $(\Lambda_a,M)$ which bounds in $(\Lambda M,M)$
already bounds in $(\Lambda_{a+D_\F},M)$.

The first estimate is called the \emph{Resonance Theorem} in the literature.
Hingston--Rademacher \cite[Theorem~1.1]{HR} proved such a result
for Finsler metrics on $S^n$ ($n>2$) over every field.
Cieliebak--Oancea--Shelukhin \cite[Theorems~6.1--6.2]{COS} proved a corresponding result for Finsler metrics on $S^2$
in characteristic $\neq 2$, and on $\mathbb{CP}^h$ ($h\ge2$),
$\mathbb{HP}^h$ ($h\ge1$) and $\mathbb{OP}^2$ ($h=2$) in characteristic $h+1$ with $h+1$ prime.

The second estimate \eqref{eq:relative-uniform-filling} is called a \emph{filling estimate} in the literature.
For $S^2$, Hingston \cite{HingstonTwo} controlled the length needed to fill certain local cycles at iterated geodesics.
For simply connected closed manifolds, Nabutovsky--Rotman \cite[Theorem~7.5]{NRshort} studied the shortening of loop families,
and Block--Manin--Weinberger \cite[Theorem~B]{BMW} obtained filling bounds for loops depending on the homological degree.
For $S^n$ ($n\geq3$) and over $\mathbb F_2$, OpenAI \cite[Theorem~6.1]{OpenAI} proved a \emph{uniform} filling bound independent of degrees,
and Chen--Deng--Zhang \cite[Corollary~3.4(1)]{CDZ} extended it to every simply connected CROSS.

To prove Theorem~\ref{th:ordinary}, we first establish both estimates for the length functional on $\Omega M$ and then pass to $\Lambda M$, following the strategy of \cite[\S\S2--3]{CDZ}.

\subsection{Critical levels and the based loop (co)product}\label{sec:levels}
Let $M$ and $\F$ satisfy the assumptions of Theorem~\ref{th:ordinary}.
For $0\neq z\in H_j(\Omega M;\F)$ and $0\neq z'\in H_{j'}(\Omega M;\F)$, one checks by definition that
\begin{equation}\label{eq:pontryagin-critical}
 c(zz',L)\le c(z,L)+c(z',L)
\end{equation}
whenever the Pontryagin product $zz'\in H_{j+j'}(\Omega M;\F)$ is nonzero.
On the other hand, the based loop coproduct of Section~\ref{sec:coproduct} gives a lower bound for the critical level of its input, as the following lemma says.

\begin{lemma}\label{lem:coproduct-critical}
Let $w\in H_j(\Omega M;\F)$.
If $\vee(w)$ has a nonzero component in $H_k\otimes H_{k'}$ with $k,k'>0$,
then for any $0\neq z\in H_k(\Omega M;\F)$ and $0\neq z'\in H_{k'}(\Omega M;\F)$,
\begin{equation}
 c(w,L)\ge c(z,L)+c(z',L).\label{eq:super}
\end{equation}
\end{lemma}
\begin{proof}
As in Lemma~\ref{lem:one}, $\vee_{\mathrm{GH}}i_*=(i_*\otimes i_*)\vee$ and $i_*\colon H_*(\Omega M;\F)\to H_*(\Omega M,\{o\};\F)$ is an isomorphism in positive degrees.
By Corollary~\ref{cor:based-algebra} and Lemma~\ref{lem:sphere-coproduct}, $z$ spans $H_k(\Omega M;\F)$ and $z'$ spans $H_{k'}(\Omega M;\F)$.
For $0<b<c(z,L)$ and $0<b'<c(z',L)$, the inclusions of $\Omega M_b^L$ and $\Omega M_{b'}^L$ into $\Omega M$ therefore have zero image on homology in degrees $k$ and $k'$, respectively. Hence the duals $z^*,z^{\prime *}$ of $z,z'$ lift to
\[
 z_b^*\in H^k(\Omega M,\Omega M_b^L;\F),\qquad
 z_{b'}^{\prime *}\in H^{k'}(\Omega M,\Omega M_{b'}^L;\F).
\]
Denote their images in $H^*(\Omega M,\{o\};\F)$ by $z_o^*,z_o^{\prime *}$.
Then $z_o^*,z_o^{\prime *}$ are supported on $\{L\ge b\},\{L\ge b'\}$, respectively. Applying the support argument of \cite[Proposition~10.2]{GH} to the construction of $\wedge_{\mathrm{GH}}$ on $\Omega M$ in \cite[Proposition~9.4]{GH}, we see that $z_o^*\mathbin{\wedge_{\mathrm{GH}}}z_o^{\prime *}$ is supported on loops $\gamma$ admitting a cut at some $t\in[0,1]$ with
$\gamma(t)=o$, $L(\gamma|_{[0,t]})\ge b$, and $L(\gamma|_{[t,1]})\ge b'$.
Such $\gamma$ satisfies $L(\gamma)\geq b+b'$, so $z_o^*\mathbin{\wedge_{\mathrm{GH}}}z_o^{\prime *}$ restricts to zero in $H^j(\Omega M_{b+b'}^L,\{o\};\F)$ and hence lifts to $H^j(\Omega M,\Omega M_{b+b'}^L;\F)$.
However,
\[
 \langle z_o^*\mathbin{\wedge_{\mathrm{GH}}}z_o^{\prime *},i_*w\rangle
 =\langle z_o^*\times z_o^{\prime *},\vee_{\mathrm{GH}}i_*w\rangle\ne0,
\]
since the last pairing is, up to sign, the nonzero coefficient of $z\otimes z'$ in $\vee(w)$.
It follows that $c(w,L)\ge b+b'$. Letting $b,b'$ approach $c(z,L),c(z',L)$ proves \eqref{eq:super}.
\end{proof}

\begin{lemma}\label{lem:based-critical}
There exist constants $\vartheta_\Omega>0$ and $C_\Omega>0$ such that
$|c(w,L)-\vartheta_\Omega j|\le C_\Omega$ for every $0\ne w\in H_j(\Omega M;\F)$.
\end{lemma}
\begin{proof}
First consider $h=1$. Put $c_i=c(\beta^i,L)$ where $\beta$ is as in Lemma~\ref{lem:sphere-coproduct}. By \eqref{eq:pontryagin-critical}, $c_{i+j}\leq c_i+c_j$, so by Fekete's lemma,
\[
 C_\Omega\coloneqq\lim_{i\to\infty}c_i/i=\inf_{i\ge1}c_i/i .
\]
By \eqref{eq:sphere} and \eqref{eq:super}, $c_{i+j+1}\ge c_i+c_j$ for $i,j\ge1$.
Thus $c_{m(i+1)-1}\ge mc_i$, hence
\[
 iC_\Omega\le c_i\le(i+1)C_\Omega,\qquad\text{in particular, } 0<c_1/2\le C_\Omega\le c_1<\infty .
\]
Since $\deg\beta^i=i(n-1)$, we may take $\vartheta_\Omega=C_\Omega/(n-1)$.

Next consider $h\ge2$. Put $c_0=0$, $c_i=c(y^i,L)$ and $d_i=c(\alpha y^{i-1},L)$ for $i\ge1$, where $\alpha,y$ are as in Corollary~\ref{cor:based-algebra}.
By \eqref{eq:pontryagin-critical}, $c_{i+j}\le c_i+c_j$. Since $\kappa_\F\ne0$ by Lemma~\ref{lem:one}, \eqref{eq:coproduct} and \eqref{eq:super} give $d_{i+j}\ge d_i+d_j$ for $i,j\ge1$.
Since capping with a cohomology class does not increase critical levels, Lemma~\ref{lem:based-cap} gives $c_{i-1}\le d_i$. Also, \eqref{eq:pontryagin-critical} gives $d_i\le c_{i-1}+d_1$. By Fekete's lemma,
\[
 C_\Omega\coloneqq\lim_{i\to\infty}c_i/i=\inf_{i\ge1}c_i/i=\sup_{i\ge1}d_i/i=\lim_{i\to\infty}d_i/i .
\]
Then $0<d_1\le C_\Omega\le c_1<\infty$, and for $i\ge1$,
\[
 (i-1)C_\Omega\le c_{i-1}\le d_i\le iC_\Omega .
\]
With $\vartheta_\Omega=C_\Omega/\deg y$, both $\vartheta_\Omega\deg(y^{i-1})$ and $\vartheta_\Omega\deg(\alpha y^{i-1})$ lie in $[(i-1)C_\Omega,iC_\Omega]$, so this choice suffices.
\end{proof}

\subsection{The cutting homotopy}
Let $M$ and $\F$ be as in Theorem~\ref{th:ordinary}. We now turn to \eqref{eq:relative-uniform-filling}. Suppose $z$ is a $j$-cycle in $\Omega M_a^L$ which bounds in $\Omega M$. To fill $z$ in $\Omega M_{a+D_\Omega}^L$ with $D_\Omega$ independent of $a$ and $j$, we will cut $z$ to obtain a cycle of bounded degree, fill the latter and use the Pontryagin product to return to degree $j$. Lemma~\ref{lem:square} below gives the chain homotopy needed for the last step.

On normalized singular chains over $\F$, denote by $a*b=\mu_*(a\times b)$ the chain-level Pontryagin product, where $\times$ is the simplicial cross product and $\mu$ is the concatenation of based loops, linearly reparametrized on $[0,1]$.
Fix a normalized cocycle $T$ of positive degree on $\Omega M$ such that $T|_{\Omega M_{s_T}^L}=0$ for some $s_T>0$ and $q_T=n+\deg T-1$ is even.

We use the cuts constructed over $\F_2$ in \cite[\S2.2]{CDZ}, placing interval factors first to track the signs over $\F$. Choose symmetric tubular neighborhoods $U_0,U_1$ of the diagonal with $\overline U_0\subset U_1$, and a normalized Thom cocycle $\tau$ vanishing on simplices disjoint from $\overline U_0$. For $(x,y)\in U_1$, let $[x,y]$ be the unique minimizing geodesic, of length at most $\delta_0$. For $\mathcal E:Z\to M\times M$ and $A,B:\mathcal E^{-1}(U_1)\to\Omega M$, put
$\mathcal C_{\mathcal E,A,B}(c)=B_*\big(A^*T\cap(\mathcal E^*\tau\cap c)\big)$
for simplices $c$ in $\mathcal E^{-1}(U_1)$, and put $\mathcal C_{\mathcal E,A,B}(c)=0$ for simplices disjoint from $\mathcal E^{-1}(\overline U_0)$. In each cap product we evaluate the cochain on the front face. Since $n+\deg T=q_T+1$ is odd, $\partial\mathcal C=-\mathcal C\partial$.

For $t\in I=[0,1]$ and $(\gamma(t),o)\in U_1$, put
\[
 P_t(\gamma)=\gamma|_{[0,t]}\#[\gamma(t),o],\qquad
 S_t(\gamma)=[o,\gamma(t)]\#\gamma|_{[t,1]},
\]
where $\#$ gives each path half the time. Let $\pi$ be the projection to normalized chains and $\mathfrak s$ its chain section with image $\bigcap_{i=1}^k\ker d_i$ in degree $k$, where $d_i$ are the face maps. As in \cite[p.~11]{CDZ}, put $\mathsf S_m=\pi\,\mathrm{Sd}^m\mathfrak s$ and $[I]^{(m)}=\mathrm{Sd}^m[I]$, where $\mathrm{Sd}$ denotes barycentric subdivision on unnormalized chains. Use the same $m$ on all factors and their faces. On $I\times\Omega M$ put $\mathcal E_L(t,\gamma)=(\gamma(t),o)$ and $\mathcal E_R(t,\gamma)=(o,\gamma(t))$. Define
\begin{align*}
 D_{T,m}^Lz&=\mathcal C_{\mathcal E_L,P_t,S_t}([I]^{(m)}\times\mathsf S_m z),&
 D_{T,m}^Rz&=-\mathcal C_{\mathcal E_R,S_t,P_t}([I]^{(m)}\times\mathsf S_m z)
\end{align*}
whenever $\mathcal C$ is defined on every product simplex. Both cuts lower degree by $q_T$.

\begin{lemma}\label{lem:cap-cut}
On chains for which the cuts are defined, $\partial D_{T,m}^L=D_{T,m}^L\partial$ and $\partial D_{T,m}^R=D_{T,m}^R\partial$. If $z$ is a $j$-cycle in $\Omega M$ and $U$ is a normalized cocycle of degree $j-q_T>0$ on $\Omega M$, then
\begin{equation}
 \langle U,D_{T,m}^Lz\rangle=\pm\langle[T]\times[U],\vee_{\mathrm{GH}}i_*[z]\rangle ,
 \label{eq:leftcuts}
\end{equation}
where $i_*:H_j(\Omega M;\F)\to H_j(\Omega M,\{o\};\F)$ is the natural map.
\end{lemma}
\begin{proof}
At $t=0,1$ both evaluations are constant, so their pullbacks of the positive-degree normalized cocycle $\tau$ vanish. The remaining boundary term $-[I]^{(m)}\times\mathsf S_m\partial z$ and $\partial\mathcal C=-\mathcal C\partial$ give the chain identities.

The diagonal Thom class restricts to the point Thom class on $M\times\{o\}$ up to sign. Thus capping with $\mathcal E_L^*\tau$ and applying $(P_t,S_t)$ represents $\pm\vee_{\mathrm{GH}}i_*[z]$ in relative homology by the argument of \cite[pp.~14--15]{CDZ}. Since $T,U$ vanish on $\{o\}$, pairing with $[T]\times[U]$ gives \eqref{eq:leftcuts}.
\end{proof}

The following homotopy compares cuts on opposite factors of a concatenation. For the corresponding homotopies on free loops and on based loops over $\F_2$, see \cite[Theorem~5.4]{OpenAI} and \cite[Lemma~2.7]{CDZ}, respectively.

\begin{lemma}\label{lem:square}
There exists a constant $K_{\mathrm{cut}}>0$, depending only on $U_0,U_1$, such that the following hold.
\begin{enumerate}
\item[\textup{(i)}] If $w$ is a chain in $\Omega M$ with $L(w)<a$, then for all sufficiently large $m$, the cuts $D_{T,m}^Lw,D_{T,m}^Rw$ are defined and $L(D_{T,m}^Lw),L(D_{T,m}^Rw)<a-s_T+K_{\mathrm{cut}}$.
\item[\textup{(ii)}] Let $z,v$ be cycles in $\Omega M$ of degrees $j,k$ with $\min(j,k)>\deg T$, $k$ even, $L(z)<a$ and $L(v)<c$.
For all sufficiently large $m$, there exists a chain $H_{T,m}(z,v)\in C_{j+k-q_T+1}(\Omega M;\F)$ such that
\begin{equation}
 \partial H_{T,m}(z,v)=D_{T,m}^R(v)*z-v*D_{T,m}^L(z),\quad
 L(H_{T,m}(z,v))<a+c-s_T+K_{\mathrm{cut}} .\label{eq:square}
\end{equation}
\end{enumerate}
The lower bound on $m$ can be chosen uniformly for any finite family of chains $w$ and pairs of cycles $(z,v)$.
\end{lemma}
\begin{proof}
For $(s,t,\eta,\xi)\in I^2\times(\Omega M)^2$, put $\mathcal E=(\xi(s),\eta(t))$. On $\mathcal E^{-1}(U_1)$ let
\begin{align*}
 A&=\xi|_{[0,s]}\#[\xi(s),\eta(t)]\#\eta|_{[t,1]},&
 B&=\eta|_{[0,t]}\#[\eta(t),\xi(s)]\#\xi|_{[s,1]},
\end{align*}
with equal time for the three pieces. Put
\[
 Q=\mathcal C_{\mathcal E,A,B}([I]^{(m)}\times[I]^{(m)}\times\mathsf S_m v\times\mathsf S_m z).
\]
Since $v,z$ are cycles, only the four edges contribute to $\partial Q$. At $s=1$, $\mathcal E$ and $B$ are independent of $\xi$, and at $t=0$ they are independent of $\eta$. Since $j,k>\deg T$, $\mathcal C$ vanishes on each simplex of the cross product on either edge \cite[Lemma~2.5(2)]{CDZ}. The edges $s=0$ and $t=1$ both have negative sign in $\partial[I^2]$, hence positive sign in $\partial Q$. After the length-preserving reparametrizations in \cite[p.~19]{CDZ}, their contributions are
\begin{align*}
 s=0:\quad &(A,B)=(S_t(\eta),\mu(P_t(\eta),\xi)), & &-D_{T,m}^R(v)*\mathsf S_m z,\\
 t=1:\quad &(A,B)=(P_s(\xi),\mu(\eta,S_s(\xi))), & &\mathsf S_m v*D_{T,m}^L(z).
\end{align*}
The first sign comes from the definition of $D_{T,m}^R$. On the second edge, moving the interval and the two cap products past $v$ gives no sign since $k$ is even.

Apply $\mathcal C$ to the prisms of these reparametrizations, with the interpolation interval first. Denote the resulting chains by $\Pi_s,\Pi_t$, respectively. At the corners $\mathcal E$ is constant, so $\mathcal E^*\tau=0$ there. Since $\partial\mathcal C=-\mathcal C\partial$, each prism boundary is the original edge minus the reparametrized edge. Hence
\[
 \partial(-Q+\Pi_s+\Pi_t)=D_{T,m}^R(v)*\mathsf S_m z-\mathsf S_m v*D_{T,m}^L(z).
\]
Let $h_m$ be the usual chain homotopy from $\mathrm{id}$ to $\mathrm{Sd}^m$ on unnormalized chains over $\F$. Then $\mathsf P_m=\pi h_m\mathfrak s$ satisfies $\partial\mathsf P_m+\mathsf P_m\partial=\mathsf S_m-\mathrm{id}$ as in \cite[(2.1)]{CDZ}. By Lemma~\ref{lem:cap-cut} and the evenness of $k-q_T$,
\begin{align*}
 \partial(D_{T,m}^R(v)*\mathsf P_m z)&=D_{T,m}^R(v)*(\mathsf S_m z-z),\\
 \partial(\mathsf P_m v*D_{T,m}^L(z))&=(\mathsf S_m v-v)*D_{T,m}^L(z).
\end{align*}
Thus the chain
\[
 H_{T,m}(z,v)=-Q+\Pi_s+\Pi_t-D_{T,m}^R(v)*\mathsf P_m z+\mathsf P_m v*D_{T,m}^L(z)
\]
has the boundary in \eqref{eq:square}.

On the square and its prisms, $L(A)+L(B)\le L(\xi)+L(\eta)+2\delta_0$. For a single cut the bound is $L(\gamma)+2\delta_0$. Since $T|_{\Omega M_{s_T}^L}=0$, each simplex contributing to the cap contains a point with $L(A)\ge s_T$. For sufficiently large $m$, $L(A)>s_T-1$ throughout each such simplex by \cite[Lemma~2.6]{CDZ}. This proves (i) and the length bound in \eqref{eq:square} with $K_{\mathrm{cut}}=2\delta_0+2$, since $\supp(\mathsf P_m c)\subseteq\supp c$ for every chain $c$.
\end{proof}

\subsection{Filling in the based loop space}
We first allow the length needed to fill a cycle to depend on its degree.

\begin{lemma}[{\cite[Lemma~2.17]{CDZ}}]\label{lem:fixed-degree-filling}
For each $j\ge0$ there is $B_j>0$ such that, for every $a>0$, any
$j$-cycle in $\Omega M_a^L$ bounding in $\Omega M$ bounds in $\Omega M_{a+B_j}^L$.
\end{lemma}
\begin{proof}
The proof in \cite{CDZ} works over any coefficient ring.
\end{proof}

For $j$ sufficiently large, we make the bound independent of $j$ by choosing $T$ in Lemma~\ref{lem:square} so that $j-q_T$ is bounded and $D_{T,m}^R$ sends a $q_T$-cycle to a representative of $1\in H_0(\Omega M;\F)$, as in \cite[Proposition~2.18]{CDZ}. For $r\ge1$, define the classes $v_r,w_r,\xi\in H_*(\Omega M;\F)$ and $N_r=\deg v_r$ by
\[
\begin{array}{c|c|c|c|c}
 &N_r&v_r&w_r&\xi\\ \hline
 h\ge2&r\deg y&y^r&\alpha y^{r-1}&y\\
 h=1&2r(n-1)&\beta^{2r}&\beta^{2r-1}&\beta.
\end{array}
\]
Put $L_r=c(w_r,L)$. Then $N_r=rN_1$ is even and $\deg w_r=N_r-(n-1)>0$.
In the notation of the proof of Lemma~\ref{lem:based-critical}, $c_r\le c_{r-1}+c_1\le d_r+c_1$ with $d_r=L_r$ for $h\ge2$, and $c_{2r}\le c_{2r-1}+c_1$ with $c_{2r-1}=L_r$ for $h=1$. Thus
\begin{equation}
 c(v_r,L)-L_r\le c_1 .\label{eq:cost}
\end{equation}

\begin{lemma}\label{lem:based-filling}
There is a constant $D_\Omega>0$ such that, for every $a>0$, any cycle in $\Omega M_a^L$ which bounds in $\Omega M$ bounds in $\Omega M_{a+D_\Omega}^L$.
\end{lemma}
\begin{proof}
Let $z=\partial u$ be a $j$-cycle with $L(z)<a$. For $j<N_1$ apply Lemma~\ref{lem:fixed-degree-filling}. Otherwise write $j=N_r+b$ with $0\le b<N_1$, and fix $0<\varepsilon<\min(L_r,1/2)$. As in the proof of Lemma~\ref{lem:coproduct-critical}, the dual of $w_r$ lifts to $H^{\deg w_r}(\Omega M,\Omega M^L_{L_r-\varepsilon};\F)$. Take a normalized cocycle $T_r$ representing this lift, so $s_{T_r}=L_r-\varepsilon$ and $q_{T_r}=N_r$.

Put $z_r=v_r\xi$ and choose cycles $c_v,c_z$ representing $v_r,z_r$, respectively, with $L(c_v)<c(v_r,L)+\varepsilon$. Choose $m$ large enough for the cuts of $u,z,c_v,c_z$ and for $(z,c_v),(c_z,c_v)$ in Lemma~\ref{lem:square}. We omit $m$ from the notation in the rest of the proof. The degree conditions hold since $\deg T_r<N_r\le j$ and $\deg z_r>N_r$.
We show that $[D_{T_r}^Rc_v]=1$ after rescaling $T_r$, as in \cite[Lemma~2.16]{CDZ}. In $\vee(z_r)$ the coefficient of $w_r\otimes\xi$ is $\kappa_\F\ne0$ for $h\ge2$ by \eqref{eq:coproduct} and Lemma~\ref{lem:one}, and $(-1)^{n-1}$ for $h=1$ by \eqref{eq:sphere}. Both factors have positive degree, so this component survives in $\vee_{\mathrm{GH}}i_*z_r$ \cite[Proposition~2.12]{Clivio}. Taking $U$ in \eqref{eq:leftcuts} to represent the dual of $\xi$, we get $\langle U,D_{T_r}^Lc_z\rangle\ne0$. Since $\xi$ spans $H_{\deg\xi}(\Omega M;\F)$, we may rescale $T_r$ so that $[D_{T_r}^Lc_z]=\xi$. Applying \eqref{eq:square} to $(c_z,c_v)$ gives $[D_{T_r}^Rc_v]z_r=v_r[D_{T_r}^Lc_z]=v_r\xi=z_r\ne0$, hence
\begin{equation}
 [D_{T_r}^Rc_v]=1\quad\text{in }H_0(\Omega M;\F).
 \label{eq:unit}
\end{equation}

Write $\mathbf1$ for the constant loop as a $0$-simplex. We have $D_{T_r}^Lz=\partial D_{T_r}^Lu$ by Lemma~\ref{lem:cap-cut}, and $D_{T_r}^Rc_v-\mathbf1$ bounds by \eqref{eq:unit}. These cycles have degrees $b$ and $0$, respectively. By Lemmas~\ref{lem:square}(i) and~\ref{lem:fixed-degree-filling}, there exist chains $W,V$ with
\begin{align*}
 \partial W&=D_{T_r}^Lz,& L(W)&<a-L_r+K_{\mathrm{cut}}+B_b+\varepsilon,\\
 \partial V&=D_{T_r}^Rc_v-\mathbf1,& L(V)&<c_1+K_{\mathrm{cut}}+B_0+2\varepsilon .
\end{align*}
Here we used \eqref{eq:cost} for the bound on $V$. Take $W=0$ if $D_{T_r}^Lz=0$. Since $\deg c_v=N_r$ is even, \eqref{eq:square} yields
\[
 \partial\big(H_{T_r}(z,c_v)+c_v*W-V*z\big)=\mathbf1*z .
\]
Shrinking the initial constant segment gives a length-preserving prism from $\mathbf1*z$ to $z$. By \eqref{eq:cost} and $2\varepsilon<1$, the filling lies below $a+D_\Omega$ with $D_\Omega=c_1+K_{\mathrm{cut}}+\max_{0\le i<N_1}B_i+1$.
\end{proof}

\subsection{Passage to free loops}\label{sec:free}
We cover $M$ by finitely many strongly convex balls and apply Mayer--Vietoris to the cover of $\Lambda M$ induced by $\operatorname{ev}_0$. For $P\subseteq\Lambda M$, use $P_a^L=P\cap\{L<a\}$ to define $c(z,L)$ on $H_*(P;\F)$. Fix $\vartheta=\vartheta_\Omega$ from Lemma~\ref{lem:based-critical}. Denote by $C_P$ a bound on $|c(z,L)-\vartheta j|$ for $0\ne z\in H_j(P;\F)$ and by $D_P$ a constant such that for all $a>0$, any cycle in $P_a^L$ bounding in $P$ bounds in $P_{a+D_P}^L$.

\begin{lemma}\label{lem:length-mv}
Let $\{U_1,U_2\}$ be an open cover of $Y\subseteq\Lambda M$ and put $V=U_1\cap U_2$. If the critical-length estimate with slope $\vartheta$ and the uniform filling estimate hold for $U_1,U_2,V$, then they also hold for $Y$.
\end{lemma}
\begin{proof}
We follow the proof of \cite[Lemma~3.1]{CDZ}, keeping track of the signs over $\F$. There, Step~1 proves the uniform filling estimate, and Steps~2 and~3 prove the upper and lower bounds for the critical level, respectively. For a $j$-cycle $z$ in $Y_a^L$, write $\mathsf S_m z=z_1+z_2$ with $z_i$ in $(U_i)_a^L$ for $m$ sufficiently large, using $\mathsf S_m,\mathsf P_m$ as in the proof of Lemma~\ref{lem:square}. The Mayer--Vietoris connecting map $\delta:H_j(Y;\F)\to H_{j-1}(V;\F)$ satisfies $\delta[z]=[\partial z_1]=-[\partial z_2]$.

Put $C_0=\max\{C_{U_1},C_{U_2}\}$. Whenever $\delta[z]=0$, the filling estimate for $V$ gives a chain $u$ in $V_{a+D_V}^L$ with $\partial u=\partial z_1=-\partial z_2$ ($u=0$ if $j=0$). The cycles $z_1-u$ and $z_2+u$ sum to $\mathsf S_m z$.

In Step~1, $[z]=0$, so $\delta[z]=0$ and by exactness,
\[
 ([z_1-u],[z_2+u])=((i_1)_*\xi,-(i_2)_*\xi),\qquad \xi\in H_j(V;\F),\quad i_r:V\hookrightarrow U_r.
\]
If both components vanish, take $\xi=0$ and $v=0$. Otherwise $\vartheta j\le a+D_V+C_0$ by the critical-length estimate for $U_1$ or $U_2$, so we may choose a cycle $v$ representing $\xi$ in $V$ with $L(v)<a+D_V+C_0+C_V+1$.
Put $D_0=\max\{D_{U_1},D_{U_2}\}$. By the filling estimates for $U_1,U_2$, we may take chains $b_i$ in $U_i$ with $\partial b_1=z_1-u-v$, $\partial b_2=z_2+u+v$ and $L(b_i)<a+D_V+C_0+C_V+1+D_0$. Then $\partial(b_1+b_2-\mathsf P_m z)=\mathsf S_m z-(\mathsf S_m z-z)=z$.

In Step~2, for $0\ne x\in H_j(Y;\F)$, choose a cycle $w$ in $V$ representing $\delta x$ with $L(w)<\vartheta(j-1)+C_V+1$, taking $w=0$ if $\delta x=0$.
By exactness, $w$ bounds in each $U_i$, so we may take chains $u_i$ in $U_i$ with $\partial u_i=w$ and $L(u_i)<\vartheta(j-1)+C_V+1+D_0$.
Since $\delta[u_1-u_2]=[w]=\delta x$, exactness gives $x-[u_1-u_2]=[v_1+v_2]$ for cycles $v_i$ in $U_i$. By the critical-length estimates for $U_1,U_2$, we may take $L(v_i)<\vartheta j+C_0+1$.
Thus $u_1-u_2+v_1+v_2$ represents $x$ and has length less than $\vartheta j+\max\{C_0,C_V-\vartheta+D_0\}+1$.

In Step~3, suppose $a<\vartheta j-\max\{C_V+\vartheta,C_0+D_V\}$. Since $L(\partial z_1)<a<\vartheta(j-1)-C_V$, we have $\delta[z]=0$. Then $L(z_1-u),L(z_2+u)<a+D_V<\vartheta j-C_0$, so $[z_1-u]=0$ in $H_j(U_1;\F)$ and $[z_2+u]=0$ in $H_j(U_2;\F)$. Hence $[z]=0$ in $H_j(Y;\F)$.
\end{proof}

For each nonempty intersection $U$ of balls in the cover, put $P=\operatorname{ev}_0^{-1}(U)$. By \cite[p.~32]{CDZ}, there is a homotopy equivalence $P\simeq\Omega M$ for which both maps and both homotopies increase length by at most a constant $K_U$. Thus corresponding critical levels differ by at most $K_U$. For a cycle in $P$ bounding in $P$, map a filling of its image in $\Omega M$ back to $P$ and add the chain given by the homotopy to the identity. This works over $\F$, so by Lemmas~\ref{lem:based-critical} and~\ref{lem:based-filling} we may take $C_P=C_\Omega+K_U$ and $D_P=D_\Omega+2K_U$. Both estimates hold on $\Lambda M$ by induction using Lemma~\ref{lem:length-mv}, since the overlap with each new set is a union of fewer sets of the same form \cite[Corollary~3.2]{CDZ}.

For the relative estimates, let $i:M\hookrightarrow\Lambda M$ be the inclusion of constant loops. Since $\operatorname{ev}_0i=\id$, the quotient $q:C_*(\Lambda M;\F)\to C_*(\Lambda M,M;\F)$ has a chain section $s$ given by $sq=\id-i_*(\operatorname{ev}_0)_*$. Both maps preserve length bounds. Thus $c(x,L)=c(s_*x,L)$ for every nonzero relative class $x$, and $q$ carries a filling of $s(z)$ to a filling of $z$ with the same bound, as in the proof of \cite[Corollary~3.4]{CDZ}.

\subsection{Passage from length to energy}\label{sec:length-energy}
Since $L\le F$, we have $X_a^F\subseteq X_a^L$.

\begin{lemma}\label{lem:length-energy-filtrations}
For $X=\Omega M$ or $\Lambda M$ and $a>0$, constant-speed parametrization is a homotopy inverse to $X_a^F\hookrightarrow X_a^L$. The maps and homotopies fix constant loops and commute with the inclusions for increasing $a$.
\end{lemma}
\begin{proof}
Let $\bar\gamma$ be the constant-speed parametrization of $\gamma$ starting at $\gamma(0)$. The map $\gamma\mapsto\bar\gamma$ is continuous in $H^1$ \cite[Proposition~2.2]{GH}. For $\ell=L(\gamma)>0$, put
\[
 b_\gamma(t)=\frac{1}{\ell}\int_0^t|\dot\gamma(u)|\,du,\qquad
 H_s(\gamma)(t)=\bar\gamma\big((1-s)b_\gamma(t)+st\big),\quad s,t\in[0,1],
\]
and let $H_s$ fix constant loops. Since $\gamma(t)=\bar\gamma(b_\gamma(t))$, we have $H_0(\gamma)=\gamma$ and $H_1(\gamma)=\bar\gamma$.
For $s>0$ the change of parameter has derivative at least $s$ almost everywhere, so its inverse is Lipschitz. Hence the speed of $H_s(\gamma)$ is $(1-s)|\dot\gamma|+s\ell$ almost everywhere. This also holds at $s=0$, so
\[
 L(H_s(\gamma))=\ell,\qquad F(H_s(\gamma))^2=\ell^2+(1-s)^2\big(F(\gamma)^2-\ell^2\big).
\]
Thus $H_s$ preserves $X_a^L$ and $X_a^F$, and $\bar\gamma\in X_a^F$ whenever $\gamma\in X_a^L$.

For $(s_k,\gamma_k)\to(s,\gamma)$ with $\ell>0$, we have $b_{\gamma_k}\to b_\gamma$ uniformly, so $H_{s_k}(\gamma_k)\to H_s(\gamma)$ uniformly. At a constant loop the same conclusion follows from $\gamma_k(0)\to\gamma(0)$ and $L(\gamma_k)\to0$. In an isometric embedding of $M$, uniform convergence and bounded energy give weak $L^2$ convergence of the derivatives. The energy identity gives convergence of their norms, hence $H^1$ continuity.
\end{proof}

\begin{proof}[Proof of Theorem~\ref{th:ordinary}]
By Lemma~\ref{lem:length-energy-filtrations}, $H_j(\Lambda M_a^F,M;\F)\cong H_j(\Lambda M_a^L,M;\F)$, and the isomorphism is compatible with the inclusions for increasing $a$. Hence the two estimates of Section~\ref{sec:free} hold for $F$ with the same constants and $\vartheta_\F=\vartheta_\Omega$.
\end{proof}

\section{Equivariant cohomology of energy sublevel sets}\label{sec:equiv}
The $C_p$-fixed loops in $\Lambda_{pa}$ are precisely the $p$-fold iterates of loops in $\Lambda_a$.
We use this identification to control the trace of loop reversal on the image of the
connecting map at a critical length (Proposition~\ref{connecting}).
Since $s\cdot I_p\gamma=I_p((ps)\cdot\gamma)$, we first study how $S^1$-equivariant cohomology changes when the action is precomposed with the $p$-fold covering map of $S^1$.
\subsection{Equivariant cohomology and the \texorpdfstring{$p$}{p}-fold covering of \texorpdfstring{$S^1$}{S¹}}\label{sec:circle-action}
For a Lie group $G$, a $G$-pair $(Y,Z)$ and a commutative ring $R$, write $H_G^*(Y,Z;R)=H^*(Y_G,Z_G;R)$, where $Y_G=EG\times_G Y$ is the Borel construction and $G$ acts freely on $EG$ from the right.
We mostly use $G=S^1$.
Write $H^*(B\T;\Z)=\Z[u]$, where $u\in H^2(B\T;\Z)$ is the Euler class of the tautological circle bundle $E\T\to B\T$.

Let $(X,A)$ be an $S^1$-pair with action $\sigma:S^1\times(X,A)\to(X,A)$.
Denote by
\begin{equation}\label{eq:rotation-operator}
 \Delta:H^j(X,A;R)\to H^{j-1}(X,A;R),\qquad
 \alpha\mapsto (\sigma^*\alpha)/[S^1]
\end{equation}
the \emph{rotation operator}, where $/[S^1]$ denotes the slant product with the fundamental class of $S^1$.
Then $\Delta$ is adjoint to the rotation operator in homology (cf.~\cite[(2.11)]{WangCocyclic}):
\[
 \langle\Delta\alpha,z\rangle
 =\langle\sigma^*\alpha,[S^1]\times z\rangle
 =\langle\alpha,\sigma_*([S^1]\times z)\rangle,
 \quad z\in H_{j-1}(X,A;R).
\]

For simplicity, we may also write $u$ for its images under pullback and change of coefficients.
Fix $e\in E\T$. The Gysin sequence associated to the circle bundle
$\pi:(E\T\times X,E\T\times A)\to(X_\T,A_\T)$ with coefficients in $R$ reads
\begin{equation}\label{eq:gysin}
 \begin{alignedat}{2}
 \cdots\to H^{j-2}_\T(X,A;R)
 &\xrightarrow{\cdot u}H^j_\T(X,A;R)
 &&\xrightarrow{\mathrm{res}_j}H^j(X,A;R)\\
 &\xrightarrow{\pi_!}H^{j-1}_\T(X,A;R)
 &&\xrightarrow{\:\,\cdot u\,\:}H^{j+1}_\T(X,A;R)\to\cdots,
 \end{alignedat}
\end{equation}
where $\pi_!$ is the Gysin homomorphism and we identify $(E\T\times X,E\T\times A)$ with $(X,A)$ up to homotopy.
Then $\mathrm{res}_j=\pi^*=\iota_e^*$, where
$\iota_e:(X,A)\to(X_\T,A_\T)$, $x\mapsto[e,x]$, is the inclusion of the fiber
of $(X_\T,A_\T)\to B\T$ over $[e]$.

Fix a prime $p$ and denote by $(X^{(p)},A^{(p)})$ the pair $(X,A)$ with the $S^1$-action $s\cdot_p x=(ps)\cdot x$.
To compare the two actions over $R$, we use the following circle bundle.
Let $\T\times\T$ act on $(X,A)$ by $(s_1,s_2)\cdot x=s_1\cdot x$. Then $H=\{(ps,s):s\in\T\}$ acts by $(ps,s)\cdot x=s\cdot_p x$.
The inclusion $H\subset\T\times\T$ induces a projection
\[
 \pi_H\colon (X_H,A_H)\to (X_{\T\times\T},A_{\T\times\T})\cong (X_\T\times B\T,A_\T\times B\T),
\]
where we identify $[e_1,e_2,x]$ with $([e_1,x],[e_2])$.
The character $\chi\colon\T\times\T\to\T$, $(s_1,s_2)\mapsto s_1-ps_2$ has kernel $H$, so it identifies the fiber $(\T\times\T)/H$ of $\pi_H$ with $\T$.
For $i=1,2$, consider the pullback of the universal circle bundle $E\T\to B\T$ by the map $X_\T\times B\T\to B\T$, $([e_1,x],[e_2])\mapsto[e_i]$.
Denote the Euler classes of these two circle bundles by $u_1,u_2\in H^2(X_\T\times B\T;R)$, respectively.
If their transition functions are $s_1,s_2$, then the induced transition function of $\pi_H$ is $\chi(s_1,s_2)=s_1-ps_2$.
Hence the Euler class of $\pi_H$ is $u_1-pu_2$ by \cite[Props.~3.10, 3.13(c)]{HatcherVB} applied to the associated complex line bundles.

Identifying $H$ with $\T$ by $(ps,s)\mapsto s$, we have the commutative diagram
\[
 \begin{array}{ccc}
 X_H & \xrightarrow{\pi_H} & X_\T\times B\T\\
 \big\downarrow\mathrlap{\scriptstyle\varphi} && \big\downarrow\mathrlap{\scriptstyle\mathrm{pr}_2}\\
 (X^{(p)})_\T & \xrightarrow{q_p} & B\T
 \end{array}
 \qquad
 \begin{aligned}
 \varphi([e_1,e_2,x])&=[e_2,x],\\
 q_p([e_2,x])&=[e_2].
 \end{aligned}
\]
Since $\varphi$ and $\varphi|_{A_H}$ are fiber bundles with contractible fiber $E\T$, they induce an isomorphism
\begin{equation}\label{eq:phi-borel}
 \varphi^*\colon H^*_\T(X^{(p)},A^{(p)};R)\xrightarrow{\cong} H^*(X_H,A_H;R).
\end{equation}
By the diagram, $\varphi^*q_p^*u=\pi_H^*\mathrm{pr}_2^*u=\pi_H^*u_2$.

Since $H^*(B\T;R)=R[u]$, the K\"unneth theorem gives
\[
 B_R^j\coloneqq H^j(X_\T\times B\T,A_\T\times B\T;R)
 \cong\bigoplus_{l\geq0} H^{j-2l}_\T(X,A;R)\otimes_R R u^l.
\]
Then for $\alpha_l\in H^{j-2l}_\T(X,A;R)$, we have
\begin{equation}\label{eq:euler-product}
 (u_1-pu_2)\cup(\alpha_l\times u^l)
 =(u\cup\alpha_l)\times u^l-p\alpha_l\times u^{l+1},
\end{equation}
which is useful in view of the Gysin sequence for $\pi_H$:
\begin{equation}\label{eq:gysin-H}
 \begin{alignedat}{2}
 \cdots\to B_R^{j-2}
 &\xrightarrow{\cdot(u_1-pu_2)} B_R^j
 &&\xrightarrow{\pi_H^*} H^j(X_H,A_H;R)\\
 &\xrightarrow{(\pi_H)_!} B_R^{j-1}
 &&\xrightarrow{\cdot(u_1-pu_2)} B_R^{j+1}\to\cdots.
 \end{alignedat}
\end{equation}

\begin{lemma}\label{lem:covering-comparison}
For any $S^1$-pair $(X,A)$ and any commutative ring $R$ in which $p$ is invertible, there is a graded $R$-linear isomorphism
\[
 \Psi\colon H^*_\T(X^{(p)},A^{(p)};R)\xrightarrow{\cong}H^*_\T(X,A;R),
 \qquad \Psi(u\alpha)=(u/p)\Psi(\alpha).
\]
\end{lemma}
\begin{proof}
Let $\xi=\sum_{l=0}^m\alpha_l\times u^l\in B_R^j$ with $\alpha_m\neq0$. By \eqref{eq:euler-product}, $(u_1-pu_2)\cup\xi$ has leading term $-p\alpha_m\times u^{m+1}\neq0$. Thus $B_R^j\xrightarrow{\cdot(u_1-pu_2)}B_R^{j+2}$ is injective, so \eqref{eq:gysin-H} gives
\[
 H^j_\T(X^{(p)},A^{(p)};R)
 \xleftarrow[\cong]{(\varphi^*)^{-1}\pi_H^*}
 B_R^j/(u_1-pu_2)B_R^{j-2}
 \xrightarrow[\cong]{u_2=u_1/p} H^j_\T(X,A;R).
\]
By \eqref{eq:euler-product}, the second map $[\alpha_l\times u^l]\mapsto (u/p)^l\alpha_l$ is well defined with inverse $\alpha\mapsto[\alpha\times1]$. Since $\varphi^*q_p^*u=\pi_H^*u_2$, the resulting isomorphism $\Psi$ satisfies $\Psi(u\alpha)=(u/p)\Psi(\alpha)$.
\end{proof}

For the rest of this subsection, we assume $H_j(X,A;\Z)$ is finitely generated for each $j\geq0$, $H_j(X,A;\Z)=0$ for $j\gg0$, and $H^*_\T(X,A;\Q)[u^{-1}]=0$. We will verify these later for $(X,A)=(\Lambda_a,M)$ with $a>0$ any regular value of~$F$.
By Lemma~\ref{lem:covering-comparison}, $H^*_\T(X^{(p)},A^{(p)};\Q)[u^{-1}]=0$ as well. Put $\Z_{(p)}=\{a/b\in\Q:a,b\in\Z,\ p\nmid b\}$.
\begin{lemma}\label{lem:stable-borel}
For sufficiently large $j$, the group $H^j_\T(X,A;\Z_{(p)})$ is a finite abelian $p$-group, and the map
$H^j_\T(X,A;\Z_{(p)})\xrightarrow{\cdot u} H^{j+2}_\T(X,A;\Z_{(p)})$ is an isomorphism.
\end{lemma}
\begin{proof}
By the Universal Coefficient Theorem, $H^j(X,A;\Z_{(p)})$ is finitely generated over $\Z_{(p)}$
and $H^j(X,A;\Z_{(p)})\otimes_{\Z_{(p)}}\Q\cong H^j(X,A;\Q)$.
By induction on $j$ in \eqref{eq:gysin}, both also hold for $H^j_{S^1}(X,A;\Z_{(p)})$.
For $R=\Z_{(p)}$ or $\Q$ and $j$ sufficiently large,
$H^{j+1}(X,A;R)=H^{j+2}(X,A;R)=0$, so $H^j_\T(X,A;R)\xrightarrow{\cdot u}H^{j+2}_\T(X,A;R)$ is an isomorphism. Since $H^*_\T(X,A;\Q)[u^{-1}]=0$ by assumption, each $\alpha\in H^j_\T(X,A;\Q)$ satisfies $u^k\alpha=0$ for some $k\geq1$. For large $j$, this implies $\alpha=0$, so $H^j_\T(X,A;\Q)=0$. Thus $H_\T^j(X,A;\Z_{(p)})$ is torsion, hence a finite $p$-group.
\end{proof}

Fix $\epsilon\in\{0,1\}$. For a finitely generated $\Z_{(p)}$-module $P$ put $d_p(P)=\dim_{\F_p}(P/pP)$ to be the number of cyclic summands in $P$.
By Lemma~\ref{lem:stable-borel}, the number
\begin{equation}\label{eq:cyclic-summands}
 t_\epsilon(X,A)\coloneqq d_p\big(H^j_\T(X,A;\Z_{(p)})\big),
 \qquad j\equiv\epsilon\pmod2,\quad j\gg0,
\end{equation}
is independent of the choice of such $j$.

\begin{lemma}\label{change}
We have
\begin{equation}
 t_\epsilon(X^{(p)},A^{(p)})-t_\epsilon(X,A)
 =\sum_{j\not\equiv\epsilon\,(\mathrm{mod}\,2)}\dim_{\F_p}\operatorname{coker}\mathrm{res}_j ,
 \label{eq:circle-defect}
\end{equation}
where $\mathrm{res}_j$ is the map in \eqref{eq:gysin} for the original $S^1$-action on $(X,A)$ with $R=\F_p$.
\end{lemma}
\begin{proof}
Set $a_j=b_j=b'_j=c_j=s_j=0$ for $j<0$, and for $j\geq0$ put
\[
 \begin{aligned}
 a_j&=\dim H^j(X,A;\F_p),&
 b'_j&=\dim H^j_\T(X^{(p)},A^{(p)};\F_p),\\
 b_j&=\dim H^j_\T(X,A;\F_p),&
 c_j&=\dim\ker\big(H_\T^j(X,A;\F_p)\xrightarrow{\!(\cdot u)_j\!}H_\T^{j+2}(X,A;\F_p)\big).
 \end{aligned}
\]
Put $P_j=H^j_\T(X,A;\Z_{(p)})$, $P'_j=H^j_\T(X^{(p)},A^{(p)};\Z_{(p)})$ and $s_j=d_p(P'_j)-d_p(P_j)$.
By \eqref{eq:cyclic-summands}, $s_j$ is the left-hand side of \eqref{eq:circle-defect} for $j\gg0$ with $j\equiv\epsilon\pmod2$. By \eqref{eq:gysin}, $\dim_{\F_p}\operatorname{coker}\mathrm{res}_j=c_{j-1}$. We claim that $s_j+s_{j+1}=b'_j-b_j=\sum_{0\leq i<j}c_i$ for $j\geq0$.

For the first equality, consider the long exact sequence in $S^1$-equivariant cohomology associated to the coefficient exact sequence $0\to\Z_{(p)}\xrightarrow{p\cdot}\Z_{(p)}\to\F_p\to0$,
\[
 \cdots\to P_j\xrightarrow{p\cdot}P_j\to H^j_\T(X,A;\F_p)
 \to P_{j+1}\xrightarrow{p\cdot}P_{j+1}\to\cdots.
\]
From it we get a short exact sequence
\[
 0\to P_j/pP_j\to H^j_\T(X,A;\F_p)\to
 \ker\big(P_{j+1}\xrightarrow{p\cdot}P_{j+1}\big)\to0,
\]
and hence
\[
 \begin{aligned}
 b_j&=d_p(P_j)+d_p(P_{j+1})-\operatorname{rank}_{\Z_{(p)}}P_{j+1},\\
 b'_j&=d_p(P'_j)+d_p(P'_{j+1})-\operatorname{rank}_{\Z_{(p)}}P'_{j+1}.
 \end{aligned}
\]
Since $\operatorname{rank}_{\Z_{(p)}}P_{j+1}=\operatorname{rank}_{\Z_{(p)}}P'_{j+1}$ by Lemma~\ref{lem:covering-comparison} and the proof of Lemma~\ref{lem:stable-borel}, we get $s_j+s_{j+1}=b'_j-b_j$.

For the second equality, the Gysin sequence \eqref{eq:gysin} gives a short exact sequence
\[
 0\to\operatorname{coker}(\cdot u)_{j-2}\to H^j(X,A;\F_p)\to\ker(\cdot u)_{j-1}\to0,
\]
hence
\[
 a_j=\dim\operatorname{coker}(\cdot u)_{j-2}+c_{j-1}=b_j-b_{j-2}+c_{j-2}+c_{j-1}.
\]
Since $u_1-pu_2=u_1$ over $\F_p$, \eqref{eq:gysin-H} gives a short exact sequence
\[
 0\to\operatorname{coker}(\cdot u_1)_{j-2}\to H^j(X_H,A_H;\F_p)\to\ker(\cdot u_1)_{j-1}\to0.
\]
By \eqref{eq:euler-product}, $(\cdot u_1)_j$ acts on $B^j_{\F_p}$ by $\bigoplus_{l\geq0}(\cdot u)_{j-2l}$ under the K\"unneth isomorphism. Then, using the isomorphism $\varphi^*$ in \eqref{eq:phi-borel}, we get
\[
 b'_j=\sum_{l\geq0}\big(\dim\operatorname{coker}(\cdot u)_{j-2l-2}+c_{j-2l-1}\big)
 =\sum_{l\geq0}a_{j-2l}=b_j+\sum_{0\leq i<j}c_i.
\]

We have proved $s_j+s_{j+1}=\sum_{0\leq i<j}c_i$, so $s_{j+2}-s_j=c_j=\dim_{\F_p}\operatorname{coker}\mathrm{res}_{j+1}$. Since $P_0,P'_0$ are free of equal rank, $s_0=0$, hence $s_1=0$. Summing over all $j\in\Z$ with $j\equiv\epsilon\pmod2$ then gives \eqref{eq:circle-defect} since $0\leq c_j\leq a_{j+1}=0$ for $j\gg0$.
\end{proof}

\begin{corollary}\label{cor:rotation-vanishing}
If $t_\epsilon(X^{(p)},A^{(p)})=t_\epsilon(X,A)$, then $\Delta H^j(X,A;\F_p)=0$ for every $j\not\equiv\epsilon\pmod2$.
\end{corollary}
\begin{proof}
By Lemma~\ref{change}, the assumption implies that $\mathrm{res}_j$ is onto for all $j\not\equiv\epsilon\pmod2$, so it suffices to show $\Delta\,\mathrm{res}_j=0$.
Denote by $\mathrm{pr}_2:\T\times(X,A)\to(X,A)$ the natural projection. Since $\iota_e\sigma(s,x)=[e,s\cdot x]=[e\cdot s,x]$, contracting the loop $s\mapsto e\cdot s$ to $e$ in $E\T$ while keeping $x$ fixed gives $\iota_e\sigma\simeq\iota_e\mathrm{pr}_2:\T\times(X,A)\to(X_\T,A_\T)$. Thus for $\alpha\in H^j_\T(X,A;\F_p)$, $\Delta\,\mathrm{res}_j\alpha=(\sigma^*\iota_e^*\alpha)/[\T]=(\mathrm{pr}_2^*\iota_e^*\alpha)/[\T]=0$.
\end{proof}
\subsection{Deformation of energy sublevel sets and local homology}\label{sec:common}
On $T_\gamma\Lambda M=H^1(\gamma^*TM)$ use the inner product
\[
 \langle V,W\rangle_1=\int_0^1
  \big(\langle V,W\rangle_g+\langle\nabla_t V,\nabla_t W\rangle_g\big)\,dt ,
\]
where $\nabla_t$ is the covariant derivative along $\gamma$. This defines a smooth Riemannian metric on the Hilbert manifold $\Lambda M$, and each $h\in O(2)$ acts by a smooth isometry.

\begin{lemma}\label{lem:regular-band}
If $[a,c]\subset(0,\infty)$ contains no critical value of $F$, the inclusion
$\Lambda_a\hookrightarrow\Lambda_c$ is an $O(2)$-equivariant homotopy equivalence relative to $M$.
\end{lemma}
\begin{proof}
Since $E:\Lambda M\to\mathbb R$ satisfies the Palais--Smale condition \cite[Theorem~3.1]{OanceaSurvey},
$\inf_{a^2\le E\le c^2}\|\nabla E\|_1>0$. Put $V=-\nabla E/(1+\|\nabla E\|_1^2)$, then this bounded vector field is complete since the metric on $\Lambda M$ is complete
\cite[Proposition~2.2]{OanceaSurvey}, and $dE(V)\le-\delta$ on $\{a^2\le E\le c^2\}$ for some $\delta>0$.
Denote by $\varphi_t$ the flow of $V$. The $O(2)$-invariance of both $E$ and the metric on $\Lambda M$ implies the equivariance of $V$ and $\varphi_t$.
For $T>(c^2-a^2)/\delta$, we have $\varphi_T(\Lambda_c)\subset\Lambda_a$.
Denote by $i:\Lambda_a\hookrightarrow\Lambda_c$ the inclusion and put $r=\varphi_T:\Lambda_c\to\Lambda_a$.
For $0\le t\le T$, $\varphi_t$ preserves $\Lambda_a$ and $\Lambda_c$ and fixes $M$ pointwise. Thus $\varphi_t$ gives the homotopies $\id_{\Lambda_c}\simeq i\circ r$ and $\id_{\Lambda_a}\simeq r\circ i$ relative to $M$.
\end{proof}

At a critical value $\ell>0$ of $F$, the critical set is a union of \emph{critical circles} $O=S^1\cdot\gamma$, where $\gamma$ is a closed geodesic of length $\ell$ and $S^1$ acts by rotation.
For a field $\F$, the groups $H_*(\Lambda_\ell\cup O,\Lambda_\ell;\F)$ and $H^*(\Lambda_\ell\cup O,\Lambda_\ell;\F)$ are called the \emph{local homology} and \emph{local cohomology} of $O$, respectively.
\begin{lemma}\label{lem:critical-circles}
Let $0<a_-<\ell<a_+$ with $a_-,a_+$ regular values of $F$. Suppose the critical set in
$\{a_-<F<a_+\}$ consists of finitely many critical circles, all at length $\ell$.
Denote by $\mathcal O_\ell$ the set of these circles and put $K_\ell=\bigcup_{O\in\mathcal O_\ell}O$.
Then for every field $\F$ there is an $O(2)$-equivariant isomorphism
\begin{equation}\label{eq:critical-circle-splitting}
 H_*(\Lambda_{a_+},\Lambda_{a_-};\F)
 \cong\bigoplus_{O\in\mathcal O_\ell} H_*(\Lambda_\ell\cup O,\Lambda_\ell;\F),
\end{equation}
where on the right-hand side, loop reversal $\rho$ exchanges the distinct summands for $O$ and $\rho O$.
Moreover, the dual isomorphism in cohomology commutes with the rotation operator $\Delta$ defined by~\eqref{eq:rotation-operator}.
\end{lemma}
\begin{proof}
For $a_-<b<\ell$, the inclusion $\Lambda_{a_-}\hookrightarrow\Lambda_b$ is a homotopy equivalence by Lemma~\ref{lem:regular-band}.
Since $\Lambda_\ell=\bigcup_{a_-<b<\ell}\Lambda_b$ is an increasing union of open sets, we get
\[
 H_*(\Lambda_{a_-};\F)\cong
 \varinjlim_{b\nearrow\ell}H_*(\Lambda_b;\F)\cong H_*(\Lambda_\ell;\F).
\]
It follows that $H_*(\Lambda_\ell,\Lambda_{a_-};\F)=0$, so the long exact sequence associated to the triple $\Lambda_{a_-}\subset\Lambda_\ell\subset\Lambda_{a_+}$ gives
\[
 H_*(\Lambda_{a_+},\Lambda_{a_-};\F)\cong H_*(\Lambda_{a_+},\Lambda_\ell;\F).
\]

In the proof of \cite[Proposition~3.13]{BangertLong}, Bangert--Long show that the inclusion $\Lambda_\ell\cup K_\ell\hookrightarrow\{F\le a_+\}$ induces
\[
 H_*(\Lambda_\ell\cup K_\ell,\Lambda_\ell;\Q)
 \cong H_*(\{F\le a_+\},\Lambda_\ell;\Q).
\]
Their proof works with arbitrary coefficients and only requires the critical circles at length $\ell$ to be isolated, which follows from our finiteness assumption on $\mathcal O_\ell$.
Since $a_+$ is a regular value of $F$, $\varphi_1$ in Lemma~\ref{lem:regular-band} is a homotopy inverse of the inclusion $(\Lambda_{a_+},\Lambda_\ell)\hookrightarrow(\{F\le a_+\},\Lambda_\ell)$.
Thus the inclusion $\Lambda_\ell\cup K_\ell\hookrightarrow\Lambda_{a_+}$ induces
\[
 H_*(\Lambda_\ell\cup K_\ell,\Lambda_\ell;\F)
 \cong H_*(\Lambda_{a_+},\Lambda_\ell;\F).
\]

Write $\mathcal O_\ell=\{O_1,\ldots,O_r\}$ and put $U_i=\Lambda_\ell\cup O_i$.
Since $U_1\cap U_2=\Lambda_\ell$, the relative Mayer--Vietoris sequence for the open sets $U_1,U_2$ gives $H_j(U_1,\Lambda_\ell;\F)\oplus H_j(U_2,\Lambda_\ell;\F)\cong H_j(U_1\cup U_2,\Lambda_\ell;\F)$.
Repeating the argument, we get
\[
 H_*(\Lambda_\ell\cup K_\ell,\Lambda_\ell;\F)
 \cong\bigoplus_{O\in\mathcal O_\ell} H_*(\Lambda_\ell\cup O,\Lambda_\ell;\F).
\]
We have proved~\eqref{eq:critical-circle-splitting}.
Since $h(\Lambda_\ell\cup O)=\Lambda_\ell\cup hO$ for $h\in O(2)$, $h_*$ sends \mbox{$H_*(\Lambda_\ell\cup O,\Lambda_\ell;\F)$} to \mbox{$H_*(\Lambda_\ell\cup hO,\Lambda_\ell;\F)$}.
If $\rho O=O$ for $O=S^1\cdot\gamma$, then $\gamma(t)=\gamma(s-t)$ for some $s\in[0,1]$, hence $\dot\gamma(s/2)=0$, contradicting $|\dot\gamma|\equiv\ell>0$, so $\rho O\ne O$.
Finally, the splitting~\eqref{eq:critical-circle-splitting} is obtained from $S^1$-equivariant inclusions of pairs, so its dual in cohomology commutes with $\Delta$.
\end{proof}

For an interval $I\subset(0,\infty)$, put
\[
 \mathcal G_I=\{\gamma(S^1):\gamma\text{ is a closed geodesic with }L(\gamma)\in I\}.
\]
Suppose $\#\mathcal G_{(0,T]}<\infty$ for every $T>0$. Write $\mathcal G_{(0,\infty)}=\{\Gamma_i:i\in\mathcal I\}$. For each $i\in\mathcal I$, choose an oriented prime closed geodesic $\gamma_i$ parametrizing $\Gamma_i$ and put $\ell_i=L(\gamma_i)$.
Then the critical circles of $F$ at positive values are precisely the rotation orbits of
$I_m\gamma_i$ and $\rho I_m\gamma_i$ for $m\ge1$ \cite[p.~4]{OanceaSurvey}.
Only finitely many such circles lie below any given energy, so each is isolated in the critical set of $E$.

Denote by $\lambda(\gamma)$ and $\nu(\gamma)=\dim\ker d^2E(\gamma)$ the Morse index and nullity
of a closed geodesic $\gamma$
\cite[\S3]{OanceaSurvey}. The mean index and mean frequency of $\gamma_i$ are
\[
 \alpha_i=\lim_{m\to\infty}\frac{\lambda(I_m\gamma_i)}m,\qquad
 \bar\alpha_i=\frac{\alpha_i}{\ell_i}.
\]

\begin{lemma}\label{lem:iterate-local-homology}
Let $O$ be the rotation orbit of $I_m\gamma_i$ or $\rho I_m\gamma_i$.
For every field $\F$,
\begin{equation}\label{eq:index}
 \begin{gathered}
 H_j(\Lambda_{m\ell_i}\cup O,\Lambda_{m\ell_i};\F)\ne0\ \Rightarrow\ |j-\bar\alpha_i m\ell_i|\le n,\\
 \sum_j\dim_{\F}H_j(\Lambda_{m\ell_i}\cup O,\Lambda_{m\ell_i};\F)\le B_i(\F),
 \end{gathered}
\end{equation}
where $B_i(\F)$ is independent of $m$.
\end{lemma}
\begin{proof}
Since $\rho$ identifies the local homology groups of $O$ and $\rho O$,
we may assume $O=S^1\cdot I_m\gamma_i$. Put $\lambda_m=\lambda(I_m\gamma_i)$ and $\nu_m=\nu(I_m\gamma_i)$.
If \mbox{$H_j(\Lambda_{m\ell_i}\cup O,\Lambda_{m\ell_i};\F)\ne0$}, then $\lambda_m\le j\le\lambda_m+\nu_m$ by \cite[\S2.2]{AM}.
Hence by Bott's iteration inequalities \cite[(2.4)]{AM},
\[
 \bar\alpha_i m\ell_i-n=m\alpha_i-n\le\lambda_m\le j\le\lambda_m+\nu_m
 \le m\alpha_i+n=\bar\alpha_i m\ell_i+n .
\]
The argument of \cite[(3.5)]{AM} gives the second estimate for each fixed $i$.
\end{proof}

We use the filling estimate~\eqref{eq:relative-uniform-filling} to bound the kernel of
$i^\F_{a,j}:H_j(\Lambda_a,M;\F)\to H_j(\Lambda M,M;\F)$ in terms of the geodesics of length close to $a$.

\begin{lemma}\label{lem:finite-fill}
Suppose $\#\mathcal G_{(0,T]}<\infty$ for every $T>0$ and \eqref{eq:relative-uniform-filling} holds over $\F$.
Let $\mathcal F$ be a finite family of closed geodesic images and $W>D_\F$.
Then for every regular value $a>0$ of $F$ with $\mathcal G_{[a,a+W]}\subseteq\mathcal F$,
\[
 \sum_j\dim_{\F}\ker i^\F_{a,j}
 \le 2\sum_{i:\,\Gamma_i\in\mathcal F} B_i(\F)(1+W/\ell_i).
\]
\end{lemma}
\begin{proof}
Choose a regular value $a'\in(a+D_\F,a+W)$ of $F$. By \eqref{eq:relative-uniform-filling} and
the exact sequence of the triple $M\subset\Lambda_a\subset\Lambda_{a'}$,
\[
 \begin{aligned}
 \ker i^\F_{a,j}
 &=\ker\big(H_j(\Lambda_a,M;\F)\to H_j(\Lambda_{a'},M;\F)\big)\\
 &=\im\big(H_{j+1}(\Lambda_{a'},\Lambda_a;\F)\to H_j(\Lambda_a,M;\F)\big).
 \end{aligned}
\]
Inserting a regular value of $F$ between each pair of consecutive critical lengths in $(a,a')$
and using the exact sequences of successive triples and Lemma~\ref{lem:critical-circles}, we obtain
\[
 \dim_\F H_{j+1}(\Lambda_{a'},\Lambda_a;\F)
 \le\sum_{a<\ell<a'}\ \sum_{O\subset F^{-1}(\ell)}
 \dim_\F H_{j+1}(\Lambda_\ell\cup O,\Lambda_\ell;\F),
\]
where the sums are over critical lengths and critical circles, respectively.
For each $\Gamma_i\in\mathcal F$ there are at most $1+W/\ell_i$ multiples of $\ell_i$ in $(a,a')$,
each giving two critical circles. Summing over $j$ and applying \eqref{eq:index} proves the assertion.
\end{proof}

\subsection{Localization at a regular value}\label{sec:finite}
To apply equivariant localization to $\Lambda_a$, we first approximate loops by trigonometric polynomials
in Euclidean space.

\begin{lemma}\label{lem:equivariant-approximation}
For $0<a'<a''$ there exist a compact smooth $O(2)$-manifold $K_0$ with boundary
containing $M$ in its interior and $O(2)$-equivariant maps
\[
 (\Lambda_{a'},M)\to(K_0,M)\to(\Lambda_{a''},M)
\]
whose composition is
$O(2)$-equivariantly homotopic to the inclusion relative to $M$.
\end{lemma}
\begin{proof}
Choose an isometric embedding $M\subset\mathbb R^N$.
Denote by $\mathcal F_l\gamma$ the convolution of $\gamma:S^1\to\mathbb R^N$ with the Fej\'er kernel of order $l$.
For $\gamma\in\Lambda_{a'}$, the Cauchy--Schwarz inequality on the shorter arc from $s$ to $t$ in $S^1$ gives
$|\gamma(t)-\gamma(s)|\le a'\,d_{S^1}(s,t)^{1/2}$,
where $d_{S^1}$ is the distance on $\mathbb R/\Z$. Thus $\|\mathcal F_l\gamma-\gamma\|_\infty\to0$
uniformly in $\gamma\in\Lambda_{a'}$. Also $\|(\mathcal F_l\gamma)'\|_2\le\|\dot\gamma\|_2$
since the kernel is nonnegative with integral one.

Choose $\delta>0$ with $(1+\delta)a'<a''$ and a tubular neighborhood $U$ of $M$ on which
the nearest-point projection $\Pi:U\to M$ satisfies $\|d\Pi\|\le1+\delta$.
For $l$ sufficiently large the segment from $\gamma(t)$ to $\mathcal F_l\gamma(t)$ lies in a fixed
smaller closed tubular neighborhood contained in $U$, for all $\gamma\in\Lambda_{a'}$ and $t\in S^1$.
Fix such an $l$ and put $H_s(\gamma)=\Pi\circ\big((1-s)\gamma+s\mathcal F_l\gamma\big)$ for $0\le s\le1$.
Then $F(H_s(\gamma))\le(1+\delta)a'<a''$.
This homotopy is continuous in $H^1$, fixes $M$ and commutes with rotation and reversal since the kernel is even.

In the finite-dimensional space of $\mathbb R^N$-valued trigonometric polynomials of order $\le l$,
$\mathcal F_l(\Lambda_{a'})$ is bounded since $M$ is compact. By the above estimates, its closure
is a compact subset of the invariant open set
$\{f:f(S^1)\subset U,\ F(\Pi\circ f)<a''\}$.
Choose a smooth function with compact support in this open set and equal to one near the closure.
Averaging over $O(2)$ gives an invariant function with the same properties.
Denote this function by $\varphi$. For a regular value $c\in(0,1)$ of $\varphi$,
$K_0=\{\varphi\ge c\}$ is a compact smooth $O(2)$-manifold with boundary. Its interior contains $M$ as the constant polynomials, and
$H_1$ factors through $K_0$ by $\gamma\mapsto\mathcal F_l\gamma$ and $f\mapsto\Pi\circ f$.
\end{proof}

\begin{proposition}\label{prop:regular-localization}
Let $a>0$ be a regular value of $F$. Then $H_j(\Lambda_a,M;\Z)$ is finitely generated
for every $j\ge0$ and vanishes for sufficiently large $j$.
For every prime $p$, inclusion of the $C_p$-fixed point set induces an isomorphism
\[
 H^*_{S^1}(\Lambda_a,M;\Z_{(p)})[u^{-1}]\xrightarrow{\cong}
 H^*_{S^1}(\Lambda_a^{C_p},M;\Z_{(p)})[u^{-1}].
\]
Moreover, $H^*_{S^1}(\Lambda_a,M;\Q)[u^{-1}]=0$.
\end{proposition}
\begin{proof}
By the Palais--Smale condition we may choose $0<a'<a<a''$ such that $[a',a'']$
contains no critical value of $F$.
By Lemmas~\ref{lem:regular-band} and~\ref{lem:equivariant-approximation},
$H_j(\Lambda_a,M;\Z)$ is a direct summand of $H_j(K_0,M;\Z)$.
Since $K_0$ and $M$ are compact smooth manifolds, the first assertion follows.

Give $K_0$ a finite $S^1$-CW structure \cite[Corollary~7.2]{Illman}.
For any cell $S^1/H\times D^k$ outside $K_0^{C_p}$, $H$ is finite of order prime to $p$. Thus
\[
 H^j_{S^1}(S^1/H\times D^k,S^1/H\times\partial D^k;\Z_{(p)})
 \cong H^{j-k}(BH;\Z_{(p)})=0\quad\text{for }j>k
\]
by transfer. In particular, the relative equivariant cohomology of each such cell
vanishes in every degree after inverting $u$.
By induction over the cells of $K_0$, we obtain \mbox{$H^*_{S^1}(K_0,K_0^{C_p};\Z_{(p)})[u^{-1}]=0$}.
Since the maps and homotopies in Lemmas~\ref{lem:regular-band} and~\ref{lem:equivariant-approximation}
preserve $C_p$-fixed point sets, the same direct summand argument for the pairs
$(\Lambda_a,\Lambda_a^{C_p})$ and $(K_0,K_0^{C_p})$ gives $H^*_{S^1}(\Lambda_a,\Lambda_a^{C_p};\Z_{(p)})[u^{-1}]=0$.
The exact sequence of the triple $M\subset\Lambda_a^{C_p}\subset\Lambda_a$ now gives the desired isomorphism.
Over $\Q$ the same argument applies to all cells with finite stabilizer, and $\Lambda_a^{S^1}=M$.
\end{proof}

\subsection{A bound on the number of cyclic summands}\label{sec:cyclic}
Fix a prime $p$ and $\epsilon\in\{0,1\}$. By Proposition~\ref{prop:regular-localization},
$t_\epsilon(\Lambda_a,M)$ in \eqref{eq:cyclic-summands} is defined for every regular value $a>0$ of $F$.
We give sufficient conditions for a bound independent of $a$.

Suppose $\#\mathcal G_{(0,T]}<\infty$ for every $T>0$ and assume the following.
\begin{enumerate}
\item[\textup{(i)}] The estimate \eqref{eq:relative-critical-length} holds over $\Q$ and
\eqref{eq:relative-uniform-filling} holds over both $\Q$ and $\F_p$.
\item[\textup{(ii)}] $H_*(\Lambda M,M;\Z)$ has no $p$-torsion and
$\dim_{\F_p}H_j(\Lambda M,M;\F_p)$ is bounded independently of $j$.
\item[\textup{(iii)}] The rotation operator $\Delta$ is injective on $H^j(\Lambda M,M;\Q)$ for all sufficiently
large $j\equiv\epsilon\pmod2$.
\end{enumerate}
Put $W=1+\max\{D_\Q,D_{\F_p}\}$.

\begin{lemma}\label{bounded}
Under the above assumptions, for any finite family $\mathcal F$ of closed geodesic images
there exists a constant $C_{\mathcal F,p}$ such that $t_\epsilon(\Lambda_a,M)\le C_{\mathcal F,p}$
for every regular value $a>0$ of $F$ with $\mathcal G_{[a,a+W]}\subseteq\mathcal F$.
\end{lemma}
\begin{proof}
Fix such an $a$ and write $V_j=H^j_{S^1}(\Lambda_a,M;\Z_{(p)})$.
By \eqref{eq:gysin} we have
\[
 V_{j-2}\xrightarrow{\cdot u}V_j\xrightarrow{\mathrm{res}_j}H^j(\Lambda_a,M;\Z_{(p)})
 \xrightarrow{\pi_!}V_{j-1}.
\]
We will show that $u:V_{j-2}\to V_j$ is onto for $j\equiv\epsilon\pmod2$ with a bounded
number of exceptions, and bound $d_p(V_j/uV_{j-2})$ for the exceptional $j$.

First, by Lemma~\ref{lem:finite-fill} and (ii), there is a constant $B$ independent of $a,j$ such that
\[
 \begin{aligned}
 d_p\big(H^j(\Lambda_a,M;\Z_{(p)})\big)
 &\le\dim_{\F_p}H_j(\Lambda_a,M;\F_p)\\
 &=\dim_{\F_p}\ker i^{\F_p}_{a,j}+\dim_{\F_p}\im i^{\F_p}_{a,j}\le B ,
 \end{aligned}
\]
where the first inequality follows from the coefficient exact sequence and duality over $\F_p$.
Since $\mathrm{res}_j$ embeds $V_j/uV_{j-2}$ in $H^j(\Lambda_a,M;\Z_{(p)})$ and $\Z_{(p)}$ is a PID,
$d_p(V_j/uV_{j-2})\le B$.

Put $\vartheta=\vartheta_\Q$, $C=C_\Q$ and choose $j_0\ge2$ such that (iii) holds for
$j>j_0$ of parity $\epsilon$. Let $E_a$ consist of the integers $0\le j\le j_0$
and all nonnegative integers $j$ satisfying
\[
 \begin{aligned}
 &|j-a/\vartheta|\le C/\vartheta+2,\qquad\text{or}\\
 &|j-\bar\alpha_i a|\le n+\bar\alpha_i W+2
 \quad\text{for some }\Gamma_i\in\mathcal F .
 \end{aligned}
\]
Since $\mathcal F$ is finite and the lengths of the intervals are independent of $a$,
there is an $N$ independent of $a$ with $\#E_a\le N$.

Let $j\notin E_a$ with $j\ge0$ and $j\equiv\epsilon\pmod2$.
Choose a regular value $a'\in(a+W-1,a+W)$ of $F$.
For any critical length $\ell=m\ell_i\in(a,a')$ and $k=j,j+1$,
$|k-\bar\alpha_i\ell|\ge |j-\bar\alpha_i a|-1-\bar\alpha_i W>n$.
Thus by \eqref{eq:index} and Lemma~\ref{lem:critical-circles},
$H_k(\Lambda_{a'},\Lambda_a;\F)=0$ for $k=j,j+1$ and $\F=\Q,\F_p$.
As in the proof of Lemma~\ref{lem:finite-fill}, \eqref{eq:relative-uniform-filling} now gives
$\ker i^\F_{a,j-1}=\ker i^\F_{a,j}=0$ for both fields.

We claim that $\Delta:H^j(\Lambda_a,M;\Z_{(p)})\to H^{j-1}(\Lambda_a,M;\Z_{(p)})$ is injective.
First consider coefficients in $\Q$. Since $|j-a/\vartheta|>C/\vartheta+2$,
either $a>\vartheta j+C$ or $a<\vartheta(j-1)-C$.
In the first case $i^\Q_{a,j-1},i^\Q_{a,j}$ are also onto by \eqref{eq:relative-critical-length},
so their duals are isomorphisms. Since $\Lambda_a\hookrightarrow\Lambda M$ is $S^1$-equivariant,
$\Delta(i^\Q_{a,j})^*=(i^\Q_{a,j-1})^*\Delta$, and the assertion over $\Q$ follows from (iii).
In the second case $i^\Q_{a,j}=0$ by \eqref{eq:relative-critical-length}, so $H^j(\Lambda_a,M;\Q)=0$.

It suffices now to show that $H^j(\Lambda_a,M;\Z_{(p)})$ is torsion-free.
Otherwise, by the Universal Coefficient Theorem and Proposition~\ref{prop:regular-localization},
$H_{j-1}(\Lambda_a,M;\Z_{(p)})$ has a nonzero cyclic torsion summand.
A generator of this summand maps to zero in $H_{j-1}(\Lambda M,M;\Z_{(p)})$ by (ii).
By the Universal Coefficient Theorem, its reduction modulo $p$ is nonzero under the natural injection
\[
 H_{j-1}(\Lambda_a,M;\Z_{(p)})\otimes_{\Z_{(p)}}\F_p
 \hookrightarrow H_{j-1}(\Lambda_a,M;\F_p).
\]
This contradicts $\ker i^{\F_p}_{a,j-1}=0$ and proves the claim.

Pulling $\pi:E\T\times\Lambda_a\to(\Lambda_a)_\T$ back along itself gives a trivial circle bundle,
with the other projection given by $(s,e,\gamma)\mapsto(e\cdot s,(-s)\cdot\gamma)$.
Hence by naturality of the Gysin homomorphism,
\[
 \mathrm{res}_{j-1}\pi_!(x)=\pm(\sigma^*x)/[S^1]=\pm\Delta x,\qquad
 x\in H^j(\Lambda_a,M;\Z_{(p)}).
\]
Thus $\pi_!$ is injective, so $u:V_{j-2}\to V_j$ is onto.
Combining this with the bound for $j\in E_a$, we obtain
\[
 d_p(V_j)\le d_p(V_{j-2})+d_p(V_j/uV_{j-2})
 \le d_p(V_{j-2})+B\mathbf1_{j\in E_a}\qquad(j\equiv\epsilon\pmod2).
\]
Since $V_j=0$ for $j<0$, this gives $t_\epsilon(\Lambda_a,M)\le BN$ by \eqref{eq:cyclic-summands}.
\end{proof}

In particular, if there are only finitely many closed geodesic images, we can take $\mathcal F$ to be
the family of all such images and obtain a uniform bound for all regular values $a>0$ of $F$.

For any regular value $a>0$ of $F$, put $t_p(a)=t_\epsilon(\Lambda_a,M)$ and
\[
 \mu_p(a)=\sum_{j\not\equiv\epsilon\,(\mathrm{mod}\,2)}
 \dim_{\F_p}\operatorname{coker}\big(H^j_{S^1}(\Lambda_a,M;\F_p)\xrightarrow{\mathrm{res}_j}H^j(\Lambda_a,M;\F_p)\big).
\]
We use the following identity in Section~\ref{sec:avoid} to find intervals on which $\mu_p$ vanishes at every regular value.

\begin{lemma}\label{lem:iteration-defect}
The functions $t_p$ and $\mu_p$ are constant on each interval of positive regular values of $F$.
If $pa>0$ is a regular value of $F$, then so is $a$, and
\[
 t_p(pa)-t_p(a)=\mu_p(a)\ge0 .
\]
\end{lemma}
\begin{proof}
The first assertion follows from Lemma~\ref{lem:regular-band}.
If $a>0$ is a critical value of $F$, a closed geodesic of length $a$ has $p$th iterate of length $pa$,
so $pa$ is also a critical value of $F$.
Suppose $pa$ is a regular value of $F$. Since $F(I_p\gamma)=pF(\gamma)$ and $s\cdot I_p\gamma=I_p((ps)\cdot\gamma)$,
iteration induces an $S^1$-equivariant homeomorphism
\[
 I_p:(\Lambda_a^{(p)},M)\to(\Lambda_{pa}^{C_p},M),\qquad \gamma\mapsto\gamma_p .
\]
Indeed, the inverse takes $\xi$ to the loop $t\mapsto\xi(t/p)$ for $0\le t\le1$, and
both changes of parameter are continuous in $H^1$.

By Proposition~\ref{prop:regular-localization}, restriction from $\Lambda_{pa}$ to $\Lambda_{pa}^{C_p}$
induces an isomorphism in equivariant cohomology relative to $M$ over $\Z_{(p)}$ after inverting $u$.
Since multiplication by $u$ is an isomorphism in high degrees for both pairs by
Lemmas~\ref{lem:covering-comparison} and~\ref{lem:stable-borel}, restriction is already an isomorphism in these degrees.
Thus by \eqref{eq:circle-defect},
\[
 t_p(pa)=t_\epsilon(\Lambda_{pa}^{C_p},M)=t_\epsilon(\Lambda_a^{(p)},M)
 =t_p(a)+\mu_p(a).\qedhere
\]
\end{proof}

\subsection{Crossing one critical length}\label{sec:crossing}
Let $0<a_-<a_+$ be regular values of $F$ such that the critical set in $\{a_-<F<a_+\}$
consists of finitely many critical circles at a single length $\ell$.
Denote by
\[
 \partial_j:H^j(\Lambda_{a_-},M;\F_p)\to H^{j+1}(\Lambda_{a_+},\Lambda_{a_-};\F_p)
\]
the connecting map of the triple $M\subset\Lambda_{a_-}\subset\Lambda_{a_+}$.
Recall that the stabilizer of $I_m\gamma$ is $C_m$ if $\gamma$ is prime. In particular,
$I_m\gamma$ is fixed by $C_p$ if and only if $p\mid m$.

\begin{proposition}\label{connecting}
Suppose $\mu_p(a_-)=\mu_p(a_+)=0$ and $p\nmid m$ for every critical circle at $\ell$ with stabilizer $C_m$.
Then for every $j\ge0$ with $j\not\equiv\epsilon\pmod2$,
\[
 \im\partial_j=\Delta H^{j+2}(\Lambda_{a_+},\Lambda_{a_-};\F_p),\qquad
 \tr(\rho^*|_{\im\partial_j})=0 .
\]
\end{proposition}
\begin{proof}
We first compute $\Delta$ on the local cohomology of a critical circle $O=S^1\cdot\gamma$
at $\ell$. Let $C_m$ be the stabilizer of $\gamma$.
Choose an isometric embedding $M\subset\mathbb R^N$~and~define
\[
 \Phi:\Lambda M\times S^1\to\mathbb R,\qquad
 \Phi(\eta,s)=\int_0^1\langle\eta(t)-\gamma(t+s),\dot\gamma(t+s)\rangle\,dt .
\]
Since $\Phi(\gamma,0)=0$ and $\partial_s\Phi(\gamma,0)=-\|\dot\gamma\|_2^2<0$,
for $\eta$ near $\gamma$ there is a unique $s=s(\eta)$ near zero with $\Phi(\eta,s)=0$,
depending continuously on $\eta$. Let $\Sigma$ be a sufficiently small $C_m$-invariant
neighborhood of $\gamma$ in $\{\eta:\Phi(\eta,0)=0\}$.
Then $[s,\eta]\mapsto s\cdot\eta$ gives a homeomorphism
$S^1\times_{C_m}\Sigma\to S^1\cdot\Sigma$ onto a neighborhood of $O$.
Indeed, $\Phi(\eta,s)=\Phi((-s)\cdot\eta,0)$, so near $\gamma$ the inverse is
$\eta\mapsto[s(\eta),(-s(\eta))\cdot\eta]$. By compactness of $S^1$, only rotations near
$C_m$ can take a point of $\Sigma$ back to $\Sigma$, and uniqueness of $s(\eta)$
then implies that such rotations belong to $C_m$.

Put $B=\Sigma\cap\Lambda_\ell$ and $A=B\cup\{\gamma\}$. By excision and transfer for the
$m$-fold cover $S^1\times A\to S^1\times_{C_m}A$, since $p\nmid m$ we have
\[
 \begin{aligned}
 H^*(\Lambda_\ell\cup O,\Lambda_\ell;\F_p)
 &\cong H^*(S^1\times_{C_m}A,S^1\times_{C_m}B;\F_p)\\
 &\cong H^*(S^1\times A,S^1\times B;\F_p)^{C_m}\\
 &\cong H^*(S^1;\F_p)\otimes H^*(A,B;\F_p)^{C_m}.
 \end{aligned}
\]
Here $C_m$ acts by translations on $S^1$ and hence trivially on $H^*(S^1;\F_p)$.
Rotation lifts to translation on the first factor. Thus for $\theta\in H^1(S^1;\F_p)$
dual to $[S^1]$ and $w\in H^*(A,B;\F_p)^{C_m}$, we have
$\Delta(\theta\otimes w)=1\otimes w$ and $\Delta(1\otimes w)=0$.
It follows that $\ker\Delta=\im\Delta$ on the local cohomology of $O$.

For the rest of the proof put $V^k=H^k(\Lambda_{a_+},\Lambda_{a_-};\F_p)$.
By Lemma~\ref{lem:critical-circles}, the dual of \eqref{eq:critical-circle-splitting} commutes with $\Delta$, so the above calculation gives
$\ker(\Delta:V^{j+1}\to V^j)=\Delta V^{j+2}$.
Since $\rho(s\cdot\gamma)=(-s)\cdot\rho\gamma$, we have $\rho^*\Delta=-\Delta\rho^*$.
Hence $\rho^*$ exchanges the images of $\Delta$ on the summands for $O$ and $\rho O$,
so $\tr(\rho^*|_{\Delta V^{j+2}})=0$.

It remains to identify $\im\partial_j$ with $\Delta V^{j+2}$.
Let $r:V^*\to H^*(\Lambda_{a_+},M;\F_p)$ be induced by
$(\Lambda_{a_+},M)\hookrightarrow(\Lambda_{a_+},\Lambda_{a_-})$.
Put $\partial_{-1}=0$. By naturality and the boundary formula for the slant product,
$r\Delta=\Delta r$ and $\Delta\partial_j=\pm\partial_{j-1}\Delta$.
Since $j,j+2\not\equiv\epsilon\pmod2$ and $\mu_p(a_\pm)=0$, \eqref{eq:circle-defect} and Corollary~\ref{cor:rotation-vanishing} give
\[
 \Delta H^{j+2}(\Lambda_{a_+},M;\F_p)=0,\qquad
 \Delta H^j(\Lambda_{a_-},M;\F_p)=0 .
\]
The first equality gives $r\Delta V^{j+2}=0$ and the second gives $\Delta\partial_j=0$.
Thus by exactness in degree $j+1$,
\[
 \Delta V^{j+2}\subseteq\ker r=\im\partial_j
 \subseteq\ker(\Delta:V^{j+1}\to V^j)=\Delta V^{j+2}.\qedhere
\]
\end{proof}

\subsection{Summing traces between two regular values}\label{sec:sum}
For a regular value $a>0$ of $F$, put $T_j(a)=\tr\big(\rho^*|_{H^j(\Lambda_a,M;\F_p)}\big)\in\F_p$.
These traces are defined by Proposition~\ref{prop:regular-localization}.
Let $0<u<v$ be regular values of $F$ such that there are only finitely many critical circles in $\{u<F<v\}$.
For each critical length $\ell\in(u,v)$ choose $a_-<\ell<a_+$ as in Section~\ref{sec:crossing} and put
$z_j(\ell)=\tr(\rho^*|_{\im\partial_j})$. By Lemma~\ref{lem:regular-band} and naturality of $\partial_j$,
$z_j(\ell)$ is independent of $a_\pm$. Put $T_j(a)=z_j(\ell)=0$ for $j<0$.

\begin{lemma}\label{lem:sum-crossing-traces}
For every $j\ge0$,
\begin{equation}\label{eq:crosssum}
 \big[T_j(a)-T_{j-1}(a)\big]_{a=u}^{a=v}
 =\sum_{u<\ell<v}\big(z_{j-2}(\ell)-z_j(\ell)\big),
\end{equation}
where the sum is over critical lengths.
\end{lemma}
\begin{proof}
The triple $M\subset\Lambda_{a_-}\subset\Lambda_{a_+}$ gives a short exact sequence
\[
 0\to H^j(\Lambda_{a_+},\Lambda_{a_-};\F_p)/\im\partial_{j-1}
 \to H^j(\Lambda_{a_+},M;\F_p)\to\ker\partial_j\to0
\]
commuting with $\rho^*$. By Lemma~\ref{lem:critical-circles}, $\rho^*$ exchanges the local cohomology
summands in pairs, so its trace on $H^j(\Lambda_{a_+},\Lambda_{a_-};\F_p)$ is zero.
Thus by additivity of trace, $T_j(a_+)-T_j(a_-)=-z_{j-1}(\ell)-z_j(\ell)$.
Subtracting the equality in degree $j-1$ cancels $z_{j-1}(\ell)$.
Since $T_j$ and $T_{j-1}$ are constant on each interval of regular values by Lemma~\ref{lem:regular-band},
summing over $\ell\in(u,v)$ gives \eqref{eq:crosssum}.
\end{proof}

\section{Traces of loop reversal}\label{sec:trace}
Assume $M$ is simply connected, $n\ge2$, and $H^*(M;\Q)$ is singly generated.
As in Section~\ref{sec:based-coproduct}, write $H^*(M;\Q)=\Q[x_\Q]/(x_\Q^{h+1})$, $\deg x_\Q=d$, $n=hd$.
For a field $\F$, put
\[
 \tau_j(\F)=\tr\bigl(\rho^*:H^j(\Lambda M,M;\F)\to H^j(\Lambda M,M;\F)\bigr).
\]

\subsection{Computation of the reversal traces}\label{sec:operators}
Let $(\La V,d_M)$ be a minimal Sullivan model of $M$, with $V$ a graded $\Q$-vector space and $\La V$ the free graded-commutative algebra on $V$.
Given a basis $v_1,\dots,v_r$ of $V$, we also write $\La V=\La(v_1,\ldots,v_r)$.
The associated minimal Sullivan model for the free loop space $\Lambda M$ is
$(\La(V\oplus sV),D)$, where $Dv=d_Mv$ and $D(sv)=-s(d_Mv)$ for $v\in V$,
and the suspension operator $s\colon V\to sV$ extends to a derivation of degree $-1$ on $\La(V\oplus sV)$ with $s(sv)=0$ \cite[p.~637]{VPS}.
These models are commutative dg algebras whose cohomology rings are isomorphic to the rational cohomology rings of the spaces they model.

\begin{lemma}\label{lem:rotation-model}
The derivation $s$ induces the rotation operator $\Delta$ on $H^*(\Lambda M;\Q)$, and the involution $v\mapsto v$, $sv\mapsto-sv$ models loop reversal.
\end{lemma}
\begin{proof}
Let $(\La(t),0)$ be a minimal Sullivan model of $S^1$, where $t$ represents the class dual to the fundamental class $[S^1]$.
By \cite[Lemma~2.3]{VB}, the rotation action $\sigma\colon S^1\times\Lambda M\to\Lambda M$
is modeled by (\cite{VB} uses $\beta$ for our $s$)
\[
 \La(V\oplus sV)\to\La(t)\otimes\La(V\oplus sV),\qquad a\mapsto 1\otimes a+t\otimes s(a).
\]
Then for a cocycle $a\in(\La(V\oplus sV))^j$ and $z\in H_{j-1}(\Lambda M;\Q)$, we have
\[
 \langle\Delta[a],z\rangle=\langle\sigma^*[a],[S^1]\times z\rangle
 =\langle[t],[S^1]\rangle\langle[s(a)],z\rangle=\langle[s(a)],z\rangle.
\]
Thus $\Delta[a]=[s(a)]$. The second assertion follows from \cite[Theorem~2.1]{Burghelea}.
\end{proof}

\begin{proposition}\label{lem:rational-traces}
The following hold.
\begin{enumerate}
\item[\textup{(i)}] For every $j$, $\dim_{\Q}H^j(\Lambda M;\Q)\le1$.
\item[\textup{(ii)}] For $j\equiv n\pmod2$ with $j-1>n$, $\Delta$ is injective on $H^j(\Lambda M,M;\Q)$.
\item[\textup{(iii)}] Assume $n\ge4$. The following table gives $\tau_j(\Q)$, $\tau_{j-1}(\Q)$ for $j\in J$ with $j-1>n$, where $J$ is an arithmetic sequence of parity opposite to $n$.
In each row $m\ge1$.
\end{enumerate}
\[
\begin{array}{l|c|c|c}
 &j\in J&\tau_j(\Q)&\tau_{j-1}(\Q)\\ \hline
 d=n\text{ odd}&m(n-1)&(-1)^m&0\\
 d\text{ even},\ d\ge4&m((h+1)d-2)+d+1&0&(-1)^m\\
 d=2,\ h\ge2&2hm+3&(-1)^{m+1}&(-1)^m
\end{array}
\]
\end{proposition}
\begin{proof}
For $k>n$, the splitting long exact sequence of the pair $(\Lambda M,M)$ gives a
natural isomorphism $H^k(\Lambda M,M;\Q)\cong H^k(\Lambda M;\Q)$ commuting
with $\rho^*$ and $\Delta$.

First suppose $d$ is odd. Then $h=1$, $d=n$, and a minimal Sullivan model of~$M$~is
\[
 (H^*(M;\Q),0)\cong(\Q[x]/(x^2),0)\cong(\La(x),0).
\]
The model for $\Lambda M$ also has zero differential, so $H^*(\Lambda M;\Q)$ has basis
$1$, $(sx)^m$ ($m\ge\nobreak1$), $x(sx)^{m-1}$~($m\ge1$). By Lemma~\ref{lem:rotation-model}, we have the following table:
\[
 \begin{array}{c|c|c|c}
 &\text{degree}&\rho^*&\Delta\\ \hline
 (sx)^m&m(n-1)&(-1)^m(sx)^m&0\\
 x(sx)^{m-1}&m(n-1)+1&(-1)^{m-1}x(sx)^{m-1}&(sx)^m .
 \end{array}
\]
Since $n=d$ is odd, $n\ge3$, so all displayed degrees are distinct, and (i) follows.
Since $n$ is odd and $m(n-1)+1$ is odd, (ii) follows.
As for (iii), since $n\ge4$, $m(n-1)-1>(m-1)(n-1)+1$, so (iii) holds when $d$ is odd.

Next suppose $d$ is even. A minimal model of $M$ is
\[
 (\La(x,z),d_M),\quad \deg x=d,\quad \deg z=(h+1)d-1,\quad d_Mx=0,\quad d_Mz=x^{h+1}.
\]
The model for $\Lambda M$ is $(\La(x,sx,z,sz),D)$, and we have
$\deg(sz)=(h+1)d-2$, $D(sx)=0$, $D(sz)=-(h+1)x^h(sx)$.
Write $\La(x,sx,z,sz)=C\oplus zC$, where $C=\La(x,sx,sz)$.
There is a quasi-isomorphism
\[
 q_C\colon (C\oplus zC,D)\to (C/(x^{h+1}),D),\qquad c_1+zc_2\mapsto c_1+(x^{h+1}).
\]
Indeed, $D(zc)=x^{h+1}c-zDc$ for $c\in C$, so the linear map
$x^{h+1}c\mapsto zc$, $zc\mapsto0$ is a contracting homotopy of $\ker q_C$.
Note that $C/(x^{h+1})\cong \Q[x]/(x^{h+1})\otimes\Q[sx]/((sx)^2)\otimes\Q[sz]$. For $w\in\Q[x]/(x^{h+1})$ and $m\ge1$ we have
\[
 D(w(sz)^m)=-m(h+1)wx^h(sx)(sz)^{m-1},\qquad D(w(sx)(sz)^m)=0 .
\]
Since $\operatorname{ann}_{C/(x^{h+1})}(x^h)=(x)$, the classes of $1$,
$x^i(sz)^m$ and $x^{i-1}(sx)(sz)^m$ for $m\ge0$, $1\le i\le h$, form a basis of $H^*(\Lambda M;\Q)$.
To compute $\rho^*$ and $\Delta$, lift the cycles $x^i(sz)^m$, $x^{i-1}(sx)(sz)^m$ in $C/(x^{h+1})$ to the cycles
\[
 U_{m,i}=x^i(sz)^m+m(h+1)zx^{i-1}(sx)(sz)^{m-1},\qquad
 V_{m,i}=x^{i-1}(sx)(sz)^m
\]
in the model $\La(x,sx,z,sz)$ for $\Lambda M$, where $U_{0,i}=x^i$. By Lemma~\ref{lem:rotation-model},
\[
\begin{array}{c|c|c|c}
 &\text{degree}&\rho^*&\Delta\\ \hline
 U_{m,i}&m\deg(sz)+id&(-1)^m U_{m,i}&(i+(h+1)m)V_{m,i}\\
 V_{m,i}&m\deg(sz)+id-1&(-1)^{m+1}V_{m,i}&0 .
\end{array}
\]
The $U_{m,i}$ have even degrees, the $V_{m,i}$ have odd degrees, and all degrees are distinct within either family since $\deg(sz)>(h-1)d$.
This proves (i), and proves (ii) since $n$ is even.
To prove (iii), take $j=m\deg(sz)+d+1$. Then $U_{m,1}$ spans degree $j-1$.
Since $n\ge4$, we have $\deg(sz)=n+d-2>2$, so $(m-1)\deg(sz)+hd<j<(m+1)\deg(sz)+d-1$. Thus $H^j(\Lambda M,M;\Q)$ can contain
only $V_{m,i}$ with $(i-1)d=2$. Thus it is zero for $d\ge4$ and is spanned
by $V_{m,2}$ for $d=2$, giving the remaining two rows of the table in (iii).
\end{proof}

\subsection{Reduction of the reversal traces modulo \texorpdfstring{$p$}{p}}\label{sec:goodprimes}
\begin{proposition}\label{lem:coefficients}
For every sufficiently large prime $p$,
$H_*(\Lambda M,M;\Z)$ has no $p$-torsion. Moreover, for all $j\ge0$,
\[
 \dim_{\F_p}H^j(\Lambda M,M;\F_p)=\dim_\Q H^j(\Lambda M,M;\Q)\le1,
 \qquad \tau_j(\F_p)=\tau_j(\Q)\bmod p .
\]
\end{proposition}
\begin{proof}
Fix a sufficiently large prime $p$. By Lemma~\ref{lem:cochain-model}(i), $H^*(M;\F)\cong A_\F$
for $\F=\Q,\F_p$.
We first prove $\dim_{\F_p}H^j(\Lambda M;\F_p)=\dim_\Q H^j(\Lambda M;\Q)$. If $d$ is even, since $p\nmid h+1$,
by \cite[Theorem~10.1(2)]{OttosenBokstedt} with $r=h$ and $\alpha=d$,
$H^*(\Lambda M;\F_p)$ has basis $1,b_0^{i-1}b_m,b_0^{i-1}a_m$ $(m\ge0,\ 1\le i\le h)$,
whose degrees are the same as $1,U_{m,i},V_{m,i}$ in the proof of
Proposition~\ref{lem:rational-traces}(i), respectively.
If $d$ is odd, then $d=n$ and $A_\F=\F[x]/(x^2)$.~We~have
\[
 H^*(\Lambda M;\F)\cong HH_*(C^*(M;\F))\cong HH_*(A_\F),
\]
where the first isomorphism is due to Jones \cite{Jones}, and the second follows from
Lemma~\ref{lem:cochain-model}(ii) and invariance of Hochschild homology under
quasi-isomorphisms of dg algebras over a field \cite[Proposition~9.9.11]{Weibel}.
The normalized Hochschild complex of $A_\F$ has basis
$1[x^{\otimes m}]$, $x[x^{\otimes m}]$, $m\ge0$, in degrees $m(n-1)$, $m(n-1)+n$,
respectively, where $[x^{\otimes m}]=[x|\cdots|x]$ with $m$ copies of $x$.
The Hochschild differential $b$ is zero. Indeed, for $m\ge1$ and $a=1$ or $x$,
since $\deg x$ is odd and $x^2=0$,
\[
\begin{aligned}
 b(a[x^{\otimes m}])
 &=(-1)^{\deg a}ax[x^{\otimes(m-1)}]-xa[x^{\otimes(m-1)}]\\
 &\quad+(-1)^{\deg a}\sum_{i=1}^{m-1}a[x^{\otimes(i-1)}|x^2|x^{\otimes(m-i-1)}]=0,
\end{aligned}
\]
and so $1[x^{\otimes m}]$ and $x[x^{\otimes m}]$ $(m\ge0)$ form a basis for
$HH_*(A_\F)$, with $\F=\Q,\;\F_p$.
This proves $\dim_{\F_p}H^j(\Lambda M;\F_p)=\dim_\Q H^j(\Lambda M;\Q)$, $j\geq0$.

Since $M$ is simply connected and closed, $H_j(\Lambda M;\Z)$
is finitely generated. Set
\[
 r_j=\dim_{\F_p}\ker\bigl(H_j(\Lambda M;\Z)\xrightarrow{p\cdot}H_j(\Lambda M;\Z)\bigr)\quad (j\geq0),\qquad r_{-1}=0.
\]
By the Universal Coefficient Theorem,
\[
 r_j+r_{j-1}=\dim_{\F_p}H^j(\Lambda M;\F_p)-\dim_\Q H^j(\Lambda M;\Q)=0 .
\]
Hence $H_*(\Lambda M;\Z)$ has no $p$-torsion, and nor does
$H_*(\Lambda M,M;\Z)$ by splitting of the long exact sequence for $(\Lambda M,M)$.
Thus $H_*(\Lambda M,M;\Z_{(p)})$ is finite free in each degree, hence so is $H^*(\Lambda M,M;\Z_{(p)})$. Therefore,
\begin{equation}\label{eq:relative-coefficient-isomorphism}
 H^j(\Lambda M,M;\Z_{(p)})\otimes_{\Z_{(p)}}\F
 \cong H^j(\Lambda M,M;\F),\qquad \F=\Q,\;\F_p.
\end{equation}
Combining this with Proposition~\ref{lem:rational-traces}(i), we have
\[
 \dim_{\F_p}H^j(\Lambda M,M;\F_p)=\dim_\Q H^j(\Lambda M,M;\Q)
 \le\dim_\Q H^j(\Lambda M;\Q)\le1.
\]
Denote by $\tau_j(\Z_{(p)})$ the trace of $\rho^*$ on $H^j(\Lambda M,M;\Z_{(p)})$.
By naturality of~\eqref{eq:relative-coefficient-isomorphism}, $\tau_j(\F)$ is the image of
$\tau_j(\Z_{(p)})$ under the natural map $\Z_{(p)}\to\F$.
Thus we conclude that $\tau_j(\F_p)=\tau_j(\Q)\bmod p$.
\end{proof}

\subsection{Iterates of a finite family of prime geodesics}\label{sec:avoid}
\begin{proposition}\label{trace}
Let $(M,g)$ be a simply connected closed Riemannian manifold with $\dim M=n\ge2$ and $H^*(M;\Q)$ singly generated.
Suppose that $(M,g)$ has only finitely many closed geodesic images.
Let $J$ be a strictly increasing arithmetic sequence of positive integers
of parity opposite to $n$. For every sufficiently large prime $p$, depending
on $(M,g)$ and $J$, we have
\[
 \tau_j(\F_p)=\tau_{j-1}(\F_p)\qquad\text{for arbitrarily large }j\in J.
\]
\end{proposition}
\begin{proof}
Let $\epsilon\in\{0,1\}$ satisfy $\epsilon\equiv n\pmod2$ and let $p$ be a sufficiently large prime.
By Theorem~\ref{th:ordinary}, Proposition~\ref{lem:coefficients} and Proposition~\ref{lem:rational-traces}(ii),
conditions (i)--(iii) of Section~\ref{sec:cyclic} hold.
Taking $\mathcal F$ to be the family of all closed geodesic images in Lemma~\ref{bounded},
we see that $t_p(a)=t_\epsilon(\Lambda_a,M)$ is bounded independently of the regular value~$a>0$~of~$F$.

We first determine which critical lengths can contribute to $\tau_j(\F_p)-\tau_{j-1}(\F_p)$.
As in Section~\ref{sec:common}, choose prime closed geodesics $\gamma_1,\ldots,\gamma_r$, one for each image, with lengths $\ell_i$ and mean frequencies $\bar\alpha_i$.
Put $A=\{\bar\alpha_i:1\le i\le r,\ \bar\alpha_i>0\}$, $B=n+1$ and, for $j>B$,
\[
 W_j=\bigcup_{\alpha\in A}\left[\frac{j-B}{\alpha},\frac{j+B}{\alpha}\right].
\]
If the rotation orbit of $I_m\gamma_i$ or $\rho I_m\gamma_i$ has nonzero local cohomology over $\F_p$ in degree $k\in\{j-1,j,j+1\}$, then by \eqref{eq:index} and duality, $|j-\bar\alpha_i m\ell_i|\le |j-k|+n\le B$.
Since $j>B$, we have $\bar\alpha_i>0$ and $m\ell_i\in W_j$.

Fix a regular value $u>0$ of $F$. For sufficiently large $j$, $W_j\subset(u,\infty)$ and $H^k(\Lambda_u,M;\F_p)=0$ for $k=j-1,j$ by Proposition~\ref{prop:regular-localization} and the Universal Coefficient Theorem.
Choose a regular value $v>u$ of $F$ with $W_j\subset(u,v)$.
For any regular value $b>v$ of $F$, no critical length in $(v,b)$ lies in $W_j$. Thus Lemmas~\ref{lem:regular-band} and~\ref{lem:critical-circles} and exactness for successive triples give $H_k(\Lambda_b,\Lambda_v;\F_p)=0$ for $k=j-1,j,j+1$.
The exact sequence of the triple $M\subset\Lambda_v\subset\Lambda_b$ gives
$H_k(\Lambda_v,M;\F_p)\xrightarrow{\cong}H_k(\Lambda_b,M;\F_p)$ for $k=j-1,j$.
Since $\Lambda M=\bigcup_{b>v}\Lambda_b$, taking the direct limit over regular values $b>v$ of $F$ and dualizing over $\F_p$ gives isomorphisms
$H^k(\Lambda M,M;\F_p)\xrightarrow{\cong}H^k(\Lambda_v,M;\F_p)$ for $k=j-1,j$, commuting with $\rho^*$.
Hence by \eqref{eq:crosssum} of Lemma~\ref{lem:sum-crossing-traces},
\begin{equation}\label{eq:global-trace-difference}
 \tau_j(\F_p)-\tau_{j-1}(\F_p)
 =\sum_{\ell\in W_j}\bigl(z_{j-2}(\ell)-z_j(\ell)\bigr),
\end{equation}
where the sum is over critical lengths. Indeed, for $k=j-2,j$, the target of $\partial_k$ is the direct sum of the local cohomology groups in degree $k+1$ at $\ell$ by Lemma~\ref{lem:critical-circles}, hence vanishes for $\ell\notin W_j$. If $A=\varnothing$, the sum is empty and we are done.

Suppose $A\ne\varnothing$ and recall $\mu_p$ from Section~\ref{sec:cyclic}.
To apply Proposition~\ref{connecting} at each critical length $\ell\in W_j$, we need regular values $a_-<\ell<a_+$ of $F$ as in Section~\ref{sec:crossing} with $\mu_p(a_\pm)=0$. We also need $pm\ell_i\notin W_j$ for all $m\ge1$ and $1\le i\le r$.

We first find an interval $I$ such that $\mu_p$ vanishes at every regular value of $F$ in $p^NI/\alpha$ for all $N\ge0$ and $\alpha\in A$. Let $\mathcal R$ be the set of $x>0$ such that $x/\alpha$ is a regular value of $F$ for every $\alpha\in A$. Then $(0,\infty)\setminus\mathcal R=\{\alpha m\ell_i:\alpha\in A,\ m\ge1,\ 1\le i\le r\}$ is locally finite.
For $x\in\mathcal R$ put $T(x)=\sum_{\alpha\in A}t_p(x/\alpha)$.
By Lemma~\ref{lem:iteration-defect}, if $px\in\mathcal R$, then $x\in\mathcal R$ and
\[
 T(px)-T(x)=\sum_{\alpha\in A}\mu_p(x/\alpha)\ge0 .
\]
Since $T$ is bounded, integer-valued and locally constant, choose a nonempty open interval $I$ with compact closure in $\mathcal R$ on which $T=\max_{\mathcal R}T$.
Put $I_N=p^NI$ for $N\ge0$. If $x\in I_N$ and $px\in\mathcal R$, then $x/p^k\in\mathcal R$ for $0\le k\le N$ and
\[
 \max_{\mathcal R}T=T(x/p^N)\le\cdots\le T(x)\le T(px)\le\max_{\mathcal R}T .
\]
Thus $0=T(px)-T(x)=\sum_{\alpha\in A}\mu_p(x/\alpha)$. Each summand is nonnegative, hence zero.
Since $\{x\in I_N:px\in\mathcal R\}$ is dense in $I_N$, local constancy of $\mu_p$ gives
\begin{equation}
 \mu_p(a)=0\quad\text{for every regular value }a\in I_N/\alpha\text{ of }F,\qquad
 N\ge0,\ \alpha\in A .\label{eq:short-max}
\end{equation}

It remains to choose $j\in J$ with $[j-B,j+B]\subset I_N$ and $pm\ell_i\notin W_j$ for all $m,i$.
Let $d_0$ be the common difference of $J$ and put $\eta=\min_{\alpha\in A,\,1\le i\le r}\alpha\ell_i>0$. Assume
\begin{equation}
 p\eta>2d_0(2B+1)\,r\,\#A .\label{eq:short-prime}
\end{equation}
As $N\to\infty$, there are $|I_N|/d_0+O(1)$ integers $j\in J$ with $[j-B,j+B]\subset I_N$.
For such a $j$, $pm\ell_i\in W_j$ if and only if $|j-\alpha pm\ell_i|\le B$ for some $\alpha\in A$. In this case $\alpha pm\ell_i\in I_N$. For fixed $\alpha,i$, consecutive values of $\alpha pm\ell_i$ are at least $p\eta$ apart and each excludes at most $2B+1$ integers $j$.
Thus by \eqref{eq:short-prime} the number of excluded integers is at most
\[
 (2B+1)\,r\,\#A\left(\frac{|I_N|}{p\eta}+1\right)
 \le \frac{|I_N|}{2d_0}+O(1).
\]
Since $|I_N|=p^N|I|$ and $\inf I_N=p^N\inf I\to\infty$, there exist arbitrarily large $j\in J$ satisfying both conditions.

For each such $j$ and each critical length $\ell\in W_j$, choose
$\alpha\in A$ with $|j-\alpha\ell|\le B$. Then $\alpha\ell\in[j-B,j+B]\subset I_N$
and $\ell\ne pm\ell_i$ for all $m,i$. Choose regular values $a_-<\ell<a_+$ of $F$
in $I_N/\alpha$ enclosing no other critical length. By \eqref{eq:short-max},
$\mu_p(a_-)=\mu_p(a_+)=0$. Since $j-2\equiv j\not\equiv\epsilon\pmod2$,
Proposition~\ref{connecting} gives $z_{j-2}(\ell)=z_j(\ell)=0$.
Thus \eqref{eq:global-trace-difference} gives $\tau_j(\F_p)=\tau_{j-1}(\F_p)$.
\end{proof}

\begin{proof}[Proof of Theorem~\ref{main}]
As explained in Section~\ref{subsec:proof-strategy}, we may assume $H^*(M;\Q)$
is singly generated and $n\ge4$. Take the arithmetic sequence $J$ from Proposition \ref{lem:rational-traces}(iii). Since
$\tau_j(\Q)-\tau_{j-1}(\Q)\in\{\pm1,\pm2\}$ for every $j\in J$ with $j-1>n$,
Proposition~\ref{lem:coefficients} gives $\tau_j(\F_p)\ne\tau_{j-1}(\F_p)$
for all such $j$ and every sufficiently large prime $p$. If $(M,g)$ had only finitely
many closed geodesic images, by choosing $p$ sufficiently large for Proposition~\ref{trace}
we would have $\tau_j(\F_p)=\tau_{j-1}(\F_p)$ for arbitrarily large $j\in J$, a contradiction.
\end{proof}


\begin{thebibliography}{99}
\bibitem{AdamsCobar} J. F. Adams, \href{https://doi.org/10.1073/pnas.42.7.409}{\emph{On the cobar construction}}, Proc. Nat. Acad. Sci. U.S.A. \textbf{42} (1956), 409--412.

\bibitem{AM} L. Asselle and M. Mazzucchelli, \href{https://doi.org/10.1090/proc/13398}{\emph{On the existence of infinitely
many closed geodesics on non-compact manifolds}}, Proc. Amer. Math. Soc.
\textbf{145} (2017), 2689--2697.

\bibitem{BangertTwo} V. Bangert, \href{https://doi.org/10.1142/S0129167X93000029}{\emph{On the existence of closed geodesics on two-spheres}},
Internat. J. Math. \textbf{4} (1993), 1--10.

\bibitem{BangertLong} V. Bangert and Y. Long, \href{https://doi.org/10.1007/s00208-009-0401-1}{\emph{The existence of two closed geodesics on every Finsler 2-sphere}}, Math. Ann. \textbf{346} (2010), 335--366.

\bibitem{BMW} J. Block, F. Manin and S. Weinberger, \href{https://doi.org/10.1007/s00039-026-00752-2}{\emph{Persistent homology of function spaces}}, Geom. Funct. Anal. \textbf{36} (2026), 1295--1336.

\bibitem{Burghelea} D. Burghelea,
\href{https://doi.org/10.1090/conm/096/1022674}{\emph{The free loop space. I. Algebraic topology}},
in \emph{Algebraic topology} (Evanston, IL, 1988), Contemp. Math.
\textbf{96} (1989), 59--85.

\bibitem{ChasSullivan} M. Chas and D. Sullivan,
\href{https://arxiv.org/abs/math/9911159}{\emph{String topology}}, arXiv:math/9911159 (1999).

\bibitem{Chen} K.-T. Chen,
\href{https://doi.org/10.2307/1970846}{\emph{Iterated integrals of differential forms and loop space homology}},
Ann. of Math. (2) \textbf{97} (1973), 217--246.

\bibitem{CDZ} Z. Chen, S. Deng and H. Zhang,
\href{https://arxiv.org/abs/2610.21054v2}{\emph{Infinitely many closed geodesics on compact
rank-one symmetric spaces}}, arXiv:2610.21054v2,
28 November 2026.

\bibitem{CDZgeneral} Z. Chen, S. Deng and H. Zhang,
\href{https://arxiv.org/abs/2612.19995v1}{\emph{Infinitely many closed geodesics on manifolds with finite fundamental group}},
arXiv:2612.19995v1, 12 December 2026.

\bibitem{COS} K. Cieliebak, A. Oancea and E. Shelukhin,
\href{https://arxiv.org/abs/2608.04691v1}{\emph{Resonances and string point invertibility for compact rank one symmetric spaces}},
arXiv:2608.04691v1 (2026).

\bibitem{Clivio} J. Clivio, \href{https://arxiv.org/abs/2510.23812v1}{\emph{The Goresky--Hingston coproduct on based loop spaces}}, arXiv:2510.23812v1, 27 October 2025.

\bibitem{FranksTwo} J. Franks, \href{https://doi.org/10.1007/BF02100612}{\emph{Geodesics on $S^2$ and periodic points of annulus
homeomorphisms}}, Invent. Math. \textbf{108} (1992), 403--418.

\bibitem{GH} M. Goresky and N. Hingston, \href{https://doi.org/10.1215/00127094-2009-049}{\emph{Loop products and closed geodesics}}, Duke Math. J. \textbf{150} (2009), 117--209.

\bibitem{GM} D. Gromoll and W. Meyer, \href{https://doi.org/10.4310/jdg/1214429070}{\emph{Periodic geodesics on compact
Riemannian manifolds}}, J. Differential Geom. \textbf{3} (1969), 493--510.

\bibitem{GroveTanaka} K. Grove and M. Tanaka, \href{https://doi.org/10.1007/BF02392302}{\emph{On the number of invariant closed geodesics}}, Acta Math. \textbf{140} (1978), 33--48.

\bibitem{HatcherVB} A. Hatcher, \href{https://pi.math.cornell.edu/~hatcher/VBKT/VB.pdf}{\emph{Vector bundles and $K$-theory}}, version 2.2, November 2017.

\bibitem{HingstonTwo} N. Hingston, \href{https://doi.org/10.1155/S1073792893000285}{\emph{On the growth of the number of closed geodesics on the two-sphere}}, Internat. Math. Res. Notices (1993), no.~9, 253--262.

\bibitem{HR} N. Hingston and H.-B. Rademacher, \href{https://doi.org/10.4310/jdg/1357141508}{\emph{Resonance for loop homology of spheres}}, J. Differential Geom. \textbf{93} (2013), 133--174.

\bibitem{Illman} S. Illman, \href{https://doi.org/10.1007/BF01456063}{\emph{The equivariant triangulation theorem
for actions of compact Lie groups}}, Math. Ann. \textbf{262}
(1983), 487--501.

\bibitem{Jones} J. D. S. Jones, \href{https://doi.org/10.1007/BF01389424}{\emph{Cyclic homology and equivariant homology}}, Invent. Math. \textbf{87} (1987), 403--423.

\bibitem{Katok} A. B. Katok, \href{https://doi.org/10.1070/IM1973v007n03ABEH001958}{\emph{Ergodic perturbations of degenerate integrable Hamiltonian systems}}, Math. USSR-Izv. \textbf{7} (1973), 535--571.

\bibitem{MedinaRivera} A. M. Medina-Mardones and M. Rivera, \href{https://doi.org/10.1017/fms.2024.50}{\emph{Adams' cobar construction as a monoidal $E_\infty$-coalgebra model of the based loop space}}, Forum Math. Sigma \textbf{12} (2024), e62.

\bibitem{NRshort} A. Nabutovsky and R. Rotman,
\href{https://doi.org/10.1007/s00039-012-0207-2}{\emph{Length of geodesics and quantitative Morse theory on loop spaces}},
Geom. Funct. Anal. \textbf{23} (2013), 367--414.

\bibitem{NRW} F. Naef, M. Rivera and N. Wahl, \href{https://doi.org/10.4171/EMSS/72}{\emph{String topology in three flavors}}, EMS Surv. Math. Sci. \textbf{10} (2023), 243--305.

\bibitem{NW} F. Naef and T. Willwacher, \href{https://arxiv.org/abs/1911.06202v1}{\emph{String topology and configuration spaces of two points}}, arXiv:1911.06202v1 (2019).

\bibitem{OanceaSurvey} A. Oancea, \href{https://doi.org/10.4171/153/2}{\emph{Morse theory, closed geodesics, and the homology of free loop spaces}}, with an appendix by U. Hryniewicz, in \emph{Free Loop Spaces in Geometry and Topology}, EMS, 2015, 67--109. Numbering follows the \href{https://arxiv.org/abs/1406.3107v1}{preprint}.

\bibitem{OpenAI} OpenAI, \href{https://github.com/openai/math/blob/adc7f1241b42e322a6451854ab7e4b4c146bf78a/preprints/Infinitely-many-closed-geodesic-images-on-every-Riemannian-sphere-September-24-2026/paper.pdf}{\emph{Infinitely many closed geodesic images on every Riemannian sphere}}, preprint, 24 September 2026.

\bibitem{OttosenBokstedt} I. Ottosen and M. B\"okstedt,
\href{https://doi.org/10.2140/agt.2007.7.2165}{\emph{String cohomology groups of complex projective spaces}},
Algebr. Geom. Topol. \textbf{7} (2007), 2165--2238.

\bibitem{RiveraWang} M. Rivera and Y. Wang, \href{https://arxiv.org/abs/2510.01080v3}{\emph{Comparing dg category models for path spaces via $A_\infty$-functors}}, arXiv:2510.01080v3.

\bibitem{Sullivan} D. Sullivan, \href{https://doi.org/10.1017/CBO9780511526398.014}{\emph{Open and closed string field theory interpreted in classical algebraic topology}}, in \emph{Topology, geometry and quantum field theory}, London Math. Soc. Lecture Note Ser. \textbf{308} (2004), 344--357.

\bibitem{VB} M. Vigu\'e-Poirrier and D. Burghelea, \href{https://doi.org/10.4310/jdg/1214439821}{\emph{A model for
cyclic homology and algebraic \(K\)-theory of 1-connected topological
spaces}}, J. Differential Geom. \textbf{22} (1985), 243--253.

\bibitem{VPS} M. Vigu\'e-Poirrier and D. Sullivan, \href{https://doi.org/10.4310/jdg/1214433729}{\emph{The homology
theory of the closed geodesic problem}}, J. Differential Geom.
\textbf{11} (1976), 633--644.

\bibitem{WangCocyclic} Y. Wang, \href{https://doi.org/10.4171/JNCG/545}{\emph{A cocyclic construction of $S^1$-equivariant homology and application to string topology}}, J. Noncommut. Geom. \textbf{18} (2024), no.~3, 953--993.

\bibitem{Weibel} C. A. Weibel, \href{https://doi.org/10.1017/CBO9781139644136}{\emph{An introduction to homological algebra}}, Cambridge Stud. Adv. Math. \textbf{38}, Cambridge Univ. Press, Cambridge, 1994.

\bibitem{Ziller} W. Ziller, \href{https://doi.org/10.1007/BF01390161}{\emph{The free loop space of globally symmetric spaces}}, Invent. Math. \textbf{41} (1977), 1--22.

\end{thebibliography}
\end{document}